\documentclass[11pt,a4paper]{article}
\usepackage[utf8]{inputenc}
\usepackage[T1]{fontenc}
\usepackage{amsmath,amssymb,amsthm}
\usepackage{mathtools}
\usepackage{enumitem}
\usepackage{booktabs}
\usepackage[margin=2.5cm]{geometry}
\usepackage{authblk}

\usepackage[expansion=false]{microtype}
\usepackage[colorlinks=true,linkcolor=black,urlcolor=black,citecolor=black,anchorcolor=black,hypertexnames=false]{hyperref}
\usepackage{multicol}
\usepackage[numbers,sort&compress]{natbib}

\allowdisplaybreaks
\setlist{itemsep=2pt,topsep=4pt}

\newtheorem{theorem}{Theorem}[section]
\newtheorem{proposition}[theorem]{Proposition}
\newtheorem{lemma}[theorem]{Lemma}
\newtheorem{corollary}[theorem]{Corollary}
\theoremstyle{remark}
\newtheorem{remark}[theorem]{Remark}

\newcommand{\dint}{\displaystyle\int}
\newcommand{\dsum}{\displaystyle\sum}
\newcommand{\R}{\mathbb{R}}
\newcommand{\HH}{\mathcal H}
\newcommand{\nf}{\nabla f}
\newcommand{\xb}{\bar{x}}
\newcommand{\fb}{\bar{f}}
\DeclareMathOperator{\argmin}{argmin}
\DeclareMathOperator{\prox}{prox}
\DeclareMathOperator{\dom}{dom}
\DeclareMathOperator{\interior}{int}

\usepackage{mathptmx, amsmath, amssymb, amsfonts, amsthm, mathptmx, color}
\newcommand{\hypdef}[2]{\text{\hypertarget{#1}{(#2)}}}
\newcommand{\hypref}[2]{\text{\hyperlink{#1}{(#2)}}}

\title{\Large\bf {Rescaled} inertial dynamics with general viscous and Hessian-driven damping: {strong convergence of trajectories in continuous and discrete cases}}
\author[1]{Chbani Zaki \thanks{Email: chbaniz@uca.ac.ma}}
\author[1]{Elboulqe Youssef \thanks{Email: elboulqeyoussef@gmail.com}}
\author[1]{Riahi Hassan \thanks{Corresponding author. Email: h-riahi@uca.ac.ma}}
\affil[1]{\small\em Department of Mathematics, Faculty of Sciences Semlalia, Cadi Ayyad University of Marrakesh, Morocco.}
\date{\today}

\begin{document}
\maketitle
\pagestyle{myheadings}
\markboth{\sc Chbani, Z., Elboulqe, Y. and Riahi, H.}{\sc Chbani, Z., Elboulqe, Y. and Riahi, H.}

\begin{abstract}
{We study, in a Hilbert space, the {rescaled} inertial dynamic with viscous and Hessian-driven damping
\[
\ddot x+\alpha(t)\,\dot x+\beta(t)\,\nabla^2f(x)\,\dot x+b(t)\,\nabla f(x)=0
\]
for a convex function $f$, together with its implicit proximal discretization. We identify a broad class of coefficients, described by one Lyapunov condition which tolerates an integrable violation of the usual differential inequality. In this class the values converge with an explicit rate and the trajectories converge weakly to a minimizer; the convergence is strong when the Hessian damping is dominant or when the solution set has a nonempty interior. The proximal scheme, valid for nonsmooth functions without step-size restriction, enjoys the same properties. As a main consequence, in the critical case $\alpha(t)=3/t$ with a constant Hessian coefficient $\beta\ge0$ and $b\equiv1$, both the trajectories and the iterates of the proximal scheme converge weakly; for $\beta=0$, the continuous-time statement is consistent with recent results on Nesterov's method. The $\mathcal O$ rates improve to $o$ rates under a strict margin{, which may be violated by an integrable term}, or, even without margin, when the solution set has a nonempty interior.{ The convergence results are stable under integrable perturbations of the dynamics, which covers inexact proximal computations.}}
\end{abstract}


\section{Introduction}\label{sec:intro}

Throughout the paper, $\mathcal H$ is a real Hilbert space which is endowed with the scalar product $\langle \cdot,\cdot\rangle$, with  the associated norm $\|x\|^2= \langle x,x\rangle    $ for  $x\in \mathcal H$.
 We consider
 the convex minimization problem
\begin{equation}\label{edo0001}
 \min \left\lbrace  f (x) : \ x \in \mathcal H \right\rbrace,
\end{equation}
where $f : \mathcal H \rightarrow \mathbb R$ is a convex continuously differentiable function whose  global solution set $S:=   \argmin_{\mathcal{H}} f $  {is assumed} nonempty.\\
{Nesterov's accelerated gradient method (NAG) \cite{Nesterov83} improves the $\mathcal{O}(1/k)$ rate of gradient descent to $\mathcal{O}(1/k^2)$ for convex functions $f$ with $L$-Lipschitz gradient. Given a step size $s\in(0,1/L]$ and momentum coefficients such as $\beta_k=\frac{k-1}{k+2}$, it reads
\begin{align*}
&y_k = x_k + \beta_k (x_k - x_{k-1}) ,\\
&x_{k+1} = y_k - s \nabla f(y_k).
\end{align*}}
Su, Boyd, and Cand\`es in \cite{SBC} showed that  the inertial gradient system
\begin{equation}\label{eq:AVD}
\ddot x(t)+\frac{\alpha}{t}\,\dot x(t)+\nabla f(x(t))=0,\qquad\alpha=3 ,
\end{equation}
 can be seen as a continuous version of the accelerated 
gradient method (NAG) of Nesterov. 
By analyzing the asymptotic behavior of the trajectories of the inertial system \eqref{eq:AVD} as \(t \to +\infty\) via a suitable Lyapunov energy functional, they establish the continuous-time convergence rate \(f(x(t)) - \min_{\mathcal{H}} f = \mathcal{O}(1/t^2)\),  as \(t \to +\infty\).

The subcritical case $\alpha<3$ has been studied in {\cite{ACCR,AAD2,AD1,ACR2}}. In this case,   the objective value converges at the rate \(f(x(t)) - \min_{\mathcal{H}} f  = \mathcal{O}(1/t^{2\alpha/3})\).
For $\alpha>3$, the trajectories of \eqref{eq:AVD} converge weakly to a minimizer and $f(x(t))-\min f=\mathcal{O}(1/t^2)$ \cite{ACPR,May}. {The corresponding algorithms are discussed below.} 

The borderline case $\alpha=3$ is more delicate: the $\mathcal{O}(1/t^2)$ rate holds, but the convergence of the trajectories and iterates of Nesterov's method remained a well-known open problem for decades. The first trajectory convergence result, for this critical value \(\alpha = 3\), was justified in the one-dimensional framework in {\cite{ACR2}}. {This open question was recently settled: \cite{JR} established the convergence of both the trajectories and the iterates in finite-dimensional spaces, and, independently, \cite{BFN} proved the weak convergence of the iterates in real Hilbert spaces.} {For $\alpha<3$, a recent preprint \cite{Morteza} announces that the trajectories of the Nesterov flow may fail to converge.}

 In the context of non-autonomous dissipative dynamic systems, reparameterization in time is a simple and universal means to accelerate the convergence of trajectories.
 This is where the time rescaling parameter  $b(t)$ comes in as a factor of $\nabla f(x(t))$.
In {\cite{att6,ACR-Pafa-2019}},  in the case of  general coefficients $\gamma(\cdot)$ and $b(\cdot)$  without the Hessian damping, the authors  made an in-depth study. In the case $\gamma(t)=\frac{\alpha}{t}$,  they proved    that  under appropriate conditions on $\alpha$ and $b(\cdot)$,  $f(x(t))-\min_{\mathcal{H}}f = \mathcal{O}( \frac{1}{t^{2}b(t)})$.
Hence a clear improvement of the convergence rate by taking $b(t) \to +\infty$ as $t\to+\infty$.

Adding a Hessian-driven damping term yields systems of the form
\begin{equation}\label{eq:DIN}\tag*{$\hbox{\rm{(DIN-AVD)}}_{\alpha, \beta, b}$}
\ddot x+\alpha(t)\dot x+\beta(t)\nabla^2f(x)\dot x+b(t)\nabla f(x)=0,
\end{equation}
{introduced in \cite{APR,ACFR-MP,ABCR}.} 
The Hessian-driven damping term attenuates oscillations; moreover, since $\beta(t)\nabla^2 f(x(t))\dot x(t) = \beta(t)\frac{\mathrm{d}}{\mathrm{d}t}\nabla f(x(t))$, it can be discretized via gradient differences without evaluating Hessians~\cite{ACFR-MP}. The analyses in~\cite{ACFR-MP,ACFR} cover $\alpha(t)=\alpha/t$ for $\alpha>3$, or more generally a strict condition on the coefficients. {In the critical case $\alpha=3$ with a constant Hessian coefficient and $b\equiv1$, {there is no strict margin, and these analyses do not give the convergence of the trajectories or of the iterates.}}

{
The discrete-time theory has developed in parallel. Accelerated rates of order $\mathcal O(1/k^2)$ go back to Nesterov \cite{Nesterov83}. They were extended to nonsmooth problems by G\"uler's accelerated proximal point method \cite{Guler92} and by the inertial forward--backward algorithm FISTA \cite{BT}. The convergence of the iterates is a more delicate question than that of the values. For the momentum $\frac{k-1}{k+\alpha-1}$ with $\alpha>3$, it was proved by Chambolle and Dossal \cite{CD}, and the rate improves to $o(1/k^2)$ \cite{AP}. The critical case $\alpha=3$ was settled only recently \cite{JR,BFN}.

Hessian-driven damping can be discretized without second derivatives, since it becomes a difference of consecutive gradients; related correction terms appear in high-resolution models of accelerated methods \cite{SDJS}. Proximal and gradient algorithms built in this way enjoy fast rates for the values and the gradients \cite{ACFR-MP}. The weak convergence of their iterates was obtained in \cite{ACFR} under growth conditions with a strict margin, and for $\alpha>3$ in the case of the explicit gradient algorithm. Two questions remain: what happens on the boundary of these conditions, and whether the Hessian damping can force strong convergence. We answer them for an implicit proximal scheme derived from the same first-order formulation as the continuous system, so that the discrete Lyapunov analysis follows the continuous one line by line.
}

\paragraph{{A unified} framework for analyzing the asymptotic behavior of the trajectories.}
Throughout the paper we make the following standing assumptions on the function $f$:

\medskip

\begin{equation}\tag{H1}\label{eq:H0}
\left\{\begin{array}{l}
f: \mathcal H \rightarrow \R  \, \mbox{ is a convex function of  class} \,  {\mathcal C^1}, \,  S\neq \emptyset;  \\
\rule{0pt}{10pt}
\nabla f \, \mbox{ Lipschitz on bounded sets}.
 \end{array}\right.
\end{equation}

{
Under \eqref{eq:H0}, the Hessian of $f$ need not exist. Throughout, $\nabla^2f(x(t))\dot x(t)$ stands for $\frac d{dt}\nabla f(x(t))$, which exists for almost every $t$ when $x\in\mathcal C^1$, since $\nabla f$ is Lipschitz on bounded sets. A solution of \ref{eq:DIN} is a function $x\in\mathcal C^1$, with $\dot x$ locally absolutely continuous, which satisfies the equation almost everywhere. Moreover, the monotonicity of $\nabla f$ gives $\langle\frac d{dt}\nabla f(x(t)),\dot x(t)\rangle\ge0$ for almost every $t$.
}

{Throughout the paper, we write $F(t):=f(x(t))-\min_{\HH}f$ along a trajectory, and $F_k:=f(x_k)-\min_{\HH}f$ along the iterates.}

Let $x(\cdot)$ be a solution trajectory of  \ref{eq:DIN}.
Given $ z \in \argmin_{\mathcal{H}} f  $ assumed nonempty, we  introduce the  Lyapunov function $ \mathcal{E}(t)$ defined by
\begin{equation}\label{equ1}
\mathcal{E}_z(t)=a(t)\bigl(F(t)\bigr)+\tfrac12\|v(t)-z\|^2,
\end{equation}
where $v(t):=x(t)+\gamma(t)\dot x(t)+\xi(t)\nabla f(x(t))$.

In the variables $(x,v)$, see Proposition \ref{prop:premier-ordre}, the system \ref{eq:DIN} becomes the following first order system where the Hessian disappears:
\begin{equation}\label{eq:1st-order}
\begin{cases}
\dot v(t) =-\delta(t) \,\nf(x(t) ),\\[2pt]
\dot x(t) =\dfrac1{\gamma(t) }\,(v(t) -x(t) )-\dfrac{\xi(t) }{\gamma(t) }\,\nf(x(t) ).
\end{cases}
\end{equation}

As explained in Section~3.1, the three time-varying coefficients $\alpha(t)$, $\beta(t)$, and $b(t)$ are expressed in terms of $\gamma(t)$, $\xi(t)$, and $a(t)$ via the chain rule applied to the Lyapunov function $\mathcal{E}(t)$. As justified  later, the {choice of $\gamma$, $\xi$, and $a$ {keeping} the positive part of $\dot{\mathcal{E}}_z(t)$ under control} reads: $\hbox{for each }t\geq t_0,\;\;$
\begin{equation}\tag{H2}\label{eq:H}
\left\{\begin{array}{l}
\gamma(t) >0,\qquad a(t) >0,\qquad\xi(t) \ge0,\qquad\delta(t) :=\frac {a(t) }{\gamma(t) },\qquad{\dint_{t_0}^\infty\frac{[\dot a(t)-\delta(t)]_+}{a(t)}\,dt<\infty,}\\
\alpha(t)=\frac{1+\dot\gamma(t)}{\gamma(t)},\qquad \beta(t)=\frac{\xi(t)}{\gamma(t)},\qquad b(t)=\frac{\delta(t)+\dot\xi(t)}{\gamma(t)}.
 \end{array}\right.
\end{equation}
{Here $[s]_+:=\max\{s,0\}$. The classical requirement $\dot a\le\delta$ is the case where the integrand vanishes. We only ask that the excess of $\dot a$ over $\delta$ be integrable relatively to $a$.}

Thus, under condition \eqref{eq:H}, the considered system \ref{eq:DIN} becomes
\begin{equation}\label{eq:sys2}
\ddot x(t)+\frac{\dot\gamma(t)+1}{\gamma(t)}\,\dot x(t)+\frac{\xi(t)}{\gamma(t)}\,\nabla^2f(x(t))\dot x(t)+\frac{\delta(t)+\dot\xi(t)}{\gamma(t)}\,\nf(x(t))=0 .
\end{equation}
The class of \ref{eq:DIN} encompasses the vanishing viscous damping $\alpha(t)=\alpha/t$, any Hessian damping $\beta(t) \ge 0$ that is either sufficiently small (Theorem~\ref{thm:A}) or dominant (Theorem~\ref{thm:strong}(a)), as well as time scalings of the gradient term. The equality case $\dot{a} = \delta$ defines the boundary of this class: it marks the threshold where arguments relying on strict inequalities~\cite{ACFR} break down, and it includes the critical Nesterov systems ($\alpha = 3$) with Hessian damping.  We call it the \emph{boundary case}; it is included in our results, not singled out.

\paragraph{Contributions.}
Motivated by recent advances in the continuous aspects of {Nesterov's} accelerated gradient method, we propose conditions on \(\alpha(t), \beta(t)$ and \( b(t)\) to ensure an advancement on the asymptotic behavior of solutions of \ref{eq:DIN}. 
Before deriving statements on discrete-time algorithms, we first study the fast convergence of the values, and the weak convergence of solutions  to  minimizers of \(f\). The main contributions of this work are summarized as follows:

\begin{enumerate}
    \item \emph{Weak convergence of trajectories} ({Theorems~\ref{thm:energy} and}~\ref{thm:A}). {Condition \eqref{eq:H} allows $\dot a$ to exceed $\delta$ by an integrable quantity; this yields the critical case $\alpha=3$ with constant $\beta$ and $b\equiv1$ (Corollary~\ref{thm:critical}).} Under hypothesis \eqref{eq:H}, assuming $a(t) \to \infty$ and a suitable growth condition on $\xi$, every trajectory of \ref{eq:DIN} converges weakly to a minimizer, achieving the objective convergence rate $F(t) = \mathcal{O}(1/a(t))$. Furthermore, Theorem~\ref{thm:o}(i) establishes $\int_{t_0}^{+\infty} \gamma \|\dot x(t)\|^2dt < \infty$ under a strict version of the condition $\dot a \le \delta$.
    
    \item {\emph{Strong convergence induced by the Hessian damping} (Theorems~\ref{thm:strong} and~\ref{thm:G}). When $\int_{t_0}^{+\infty}\delta(t)/\xi(t)\,dt<\infty$, every trajectory converges \emph{strongly} to {$p:=P_S(v_\infty)$}, where $v_\infty$ is the strong limit of $v(t)$, without any geometric assumption on $f$. The same holds for every $\xi\ge0$ when $\interior S\neq\emptyset$, and we derive rates for $\|x(t)-{p}\|$. For a constant Hessian coefficient, Theorems~\ref{thm:A} and~\ref{thm:strong}(a) together cover the full range $\alpha>1$ (see Section~\ref{app:profile}).}

    \item \emph{Convergence of a discrete-time implicit proximal scheme} (Theorems~\ref{thm:schemes}, \ref{thm:C}, \ref{thm:strong-d}(a), and~\ref{thm:strong-d}(b)). Discretizing the continuous dynamics \ref{eq:DIN} leads to an implicit proximal step well suited to nonsmooth convex functions \(f\). After eliminating the auxiliary variable $v$, the Hessian term reduces to a difference of gradients evaluated at the previous proximal steps, thereby avoiding any direct subgradient evaluations.

    The generated iterates converge weakly without any step-size restriction, and strongly either in the Hessian-dominated regime or when $S$ has a nonempty interior. {This includes the critical case $\alpha=3$ with Hessian damping. Under a strict margin we obtain $o$ rates for general coefficients (Theorems~\ref{thm:o} and~\ref{thm:o-d}), and in particular $o(1/k^2)$ for $\alpha>3$ (Section~\ref{app:impl-alpha}). Note that in the boundary case the rates $\mathcal{O}(1/k^{\alpha-1})$ with $\alpha>3$ come from a proximal parameter $\lambda_k\to\infty$.}
\end{enumerate}

For the boundary case, our key tool is a linear differential identity governing the difference of squared distances to two minimizers, inspired by \cite{JR}. We extend this identity to incorporate Hessian-driven damping, general viscous damping, and implicit discretization, as well as to establish weak convergence in general Hilbert spaces (see Remark~\ref{rem:relation}).

\paragraph{Organization.}
The remainder of the paper is organized as follows. Section~\ref{sec:main} states our main results, while Section~\ref{sec:lyap} derives the underlying structure of the dynamical system. Section~\ref{sec:traj} is devoted to proving the convergence of the continuous trajectories{, and Section~\ref{sec:hessdom} to their strong convergence{. Section~\ref{sec:pert} treats perturbations and inexact computations}}. We then turn to the discrete setting: Section~\ref{sec:disc} introduces the implicit scheme, and Section~\ref{sec:iter} establishes the convergence of its iterates. {Section~\ref{app:profile0} shows that the case $\alpha(t)=\alpha/t$ of the literature is covered. Section~\ref{sec:disc-open} summarizes the extensions and states open problems.}
\section{Main convergence results}\label{sec:main}

Consider the real functions $\gamma,\xi,a\in\mathcal{C}^1([t_0,\infty))$ that satisfy \eqref{eq:H}. Define for $t\geq t_0$
\[
\alpha(t) =\frac{1+\dot\gamma(t) }{\gamma(t)}, \;\;\beta(t) =\frac{\xi(t) }{\gamma(t) },  \;\; b(t) =\frac{\delta(t) +\dot\xi(t) }{\gamma(t) }.
\] 
We write $S=\argmin_{\HH} f$ and $\fb=\min_{\HH} f$. In the continuous-time results, $f:\HH\to\R$ is convex of class {$\mathcal{C}^1$ on $\HH$} and $\nabla f$ is Lipschitz on bounded sets. In infinite dimension, this last condition also guarantees that $\nabla f$ is bounded on bounded sets, which is needed for global existence of solutions (Proposition~\ref{prop:premier-ordre}).

\subsection{Continuous-time case}

{
\begin{theorem}[Energy estimates]\label{thm:energy}
Assume \eqref{eq:H0} and \eqref{eq:H}. Let $x$ be a solution of \ref{eq:DIN}, let $z\in S$, set $F(t):=f(x(t))-\fb$ and
\[
\mathcal E_z^\star:=\mathcal E_z(t_0)+\int_{t_0}^\infty[\dot a-\delta]_+\,F\,dt .
\]
Then $\mathcal E_z^\star<\infty$, $\mathcal E_z(t)$ has a limit as $t\to\infty$, $\|v(t)-z\|\le\sqrt{2\mathcal E_z^\star}$, and
\begin{itemize}
\item[(i)] $F(t)\le\dfrac{\mathcal E_z^\star}{a(t)}$ for all $t\ge t_0$;
\item[(ii)] $\displaystyle\int_{t_0}^\infty[\delta-\dot a]_+\,F\,dt\le\mathcal E_z^\star$;
\item[(iii)] $\displaystyle\int_{t_0}^\infty\delta\,\bigl(\langle\nf(x),x-z\rangle-F\bigr)\,dt\le\mathcal E_z^\star$;
\item[(iv)] $\displaystyle\int_{t_0}^\infty\delta\,\xi\,\|\nf(x)\|^2\,dt\le\mathcal E_z^\star$;
\item[(v)] $x$ is global and bounded; if moreover $a(t)\to\infty$, every weak sequential cluster point of $x(t)$ belongs to $S$.
\end{itemize}
When $\dot a\le\delta$, one has $\mathcal E_z^\star=\mathcal E_z(t_0)$.
\end{theorem}}

{
\begin{theorem}[Weak convergence of trajectories]\label{thm:A}
Assume \eqref{eq:H0}, \eqref{eq:H}, $a(t)\to\infty$ and, with $\Phi(t):=\exp\bigl(\int_{t_0}^tds/\gamma(s)\bigr)$,
\begin{itemize}
\item[\hypdef{h:A1}{A}] $\displaystyle\limsup_{t\to\infty}\ \frac1{\Phi(t)^2}\int_{t_0}^t\frac{\Phi(s)^2}{\gamma(s)}\,\frac{\xi(s)}{a(s)}\,ds<\infty$.
\end{itemize}
Then every solution $x(t)$ of \ref{eq:DIN} converges weakly, as $t\to\infty$, to some $x_\infty\in S$.
\end{theorem}

\begin{remark}\label{rem:A1}
\begin{enumerate}
\item If $\sup_{t\ge t_0}\xi(t)/a(t)<\infty$, then \hypref{h:A1}{A} holds, since $\int_{t_0}^t\Phi^2/\gamma=(\Phi(t)^2-1)/2$. Condition \hypref{h:A1}{A} only requires that a weighted mean of $\xi/a$ be bounded; it allows $\xi/a$ to be unbounded on sets of small weight.
\item The conclusion also holds if \hypref{h:A1}{A} is replaced by \hypdef{h:A2}{A$'$}: $\xi(t)\nf(x(t))\rightharpoonup0$ as $t\to\infty$. It includes the boundary case $\dot a=\delta$.
\item For $\alpha(t)=\alpha/t$, the assumption $a(t)\to\infty$ is exactly condition \hypref{h:C5}{C5} of \cite{ACFR} (Section~\ref{app:profile}).
\end{enumerate}
\end{remark}}

{
\begin{theorem}[Velocity estimate and $o(\cdot)$ rates: continuous time]\label{thm:o}
Assume \eqref{eq:H0}, \eqref{eq:H} and the margin condition
\begin{itemize}
\item[\hypdef{h:M}{M}] for some $\varepsilon>0$, $\dint_{t_0}^\infty\frac{[\dot a+\varepsilon\,\gamma b-\delta]_+}{a}\,dt<\infty$.
\end{itemize}
\begin{enumerate}
\item[(i)] Then $\dint_{t_0}^\infty\gamma\|\dot x\|^2\,dt<\infty$.
\item[(ii)] If moreover $a(t)\to\infty$, $b\ge0$, $\gamma^2b$ is locally absolutely continuous and, for some $C>0$ and all $t$ large, $\frac d{dt}\bigl(\gamma^2b\bigr)\le C\,\gamma b$, then $\dint_{t_0}^\infty\gamma b\,F\,dt<\infty$ and, as $t\to\infty$,
\[
\|\dot x(t)\|=o\Bigl(\frac1{\gamma(t)}\Bigr),\qquad F(t)=o\Bigl(\frac1{\gamma(t)^2b(t)}\Bigr).
\]
\end{enumerate}
\end{theorem}
}
Neither \hypref{h:A1}{A} nor \hypref{h:A2}{A$'$} is needed. Since $\gamma^2b=a+\gamma\dot\xi$, one also gets $F(t)=o(1/a(t))$ as soon as $\gamma^2b\ge c\,a$ for some $c>0$, for instance when $\dot\xi\ge0$. {Condition \hypref{h:M}{M} excludes the boundary case: if $\dot a=\delta$, $\xi\ge0$ and $a\to\infty$, then $\gamma b=\delta+\dot\xi$ and
\[
\int_{t_0}^T\frac{\gamma b}a\,dt=\int_{t_0}^T\frac{dt}\gamma+\Bigl[\frac\xi a\Bigr]_{t_0}^T+\int_{t_0}^T\frac{\xi}{a\gamma}\,dt\to\infty.
\]
The boundary case is treated in Theorem~\ref{thm:o-int}.}

{
\begin{theorem}[$o$ rates without strict margin]\label{thm:o-int}
Assume \eqref{eq:H0}, \eqref{eq:H}, $a(t)\to\infty$ and, for some $C>0$ and all $t$ large, $\xi\le Ca$ and $\dot\xi\le C\delta$. Assume moreover that $\interior S\ne\emptyset$, or that $\int^\infty\delta\,(F)\,dt<\infty$. Then $\int^\infty\gamma\|\dot x\|^2dt<\infty$ and, as $t\to\infty$,
\[
F(t)=o\Bigl(\frac1{a(t)}\Bigr),\qquad\|\gamma(t)\dot x(t)+\xi(t)\nf(x(t))\|\to0 .
\]
If in addition $\xi^2\le Ca$, then $\|\dot x(t)\|=o\bigl(1/\gamma(t)\bigr)$.
\end{theorem}
The integral condition also holds under the margin $\dot a\le(1-\kappa)\,\delta$ with $\kappa\in(0,1)$. When $\interior S\ne\emptyset$, no margin is needed: the boundary case $\dot a=\delta$ is included.
}

{
\begin{theorem}[Strong convergence of trajectories]\label{thm:strong}
Assume \eqref{eq:H0}, \eqref{eq:H} and $a(t)\to\infty$, and suppose that one of the following holds:
\begin{itemize}
\item[(a)] \emph{(Hessian-dominated regime)} $\xi(t)>0$ and $\int_{t_0}^\infty\delta(t)/\xi(t)\,dt<\infty$;
\item[(b)] \emph{(nonempty interior)} $\interior S\ne\emptyset$, with $\xi\ge0$ arbitrary.
\end{itemize}
Then $\int_{t_0}^\infty\delta\,\|\nf(x)\|\,dt<\infty$, $v(t)\to v_\infty$ strongly and $x(t)\to P_S(v_\infty)$ strongly as $t\to\infty$, in addition to assertions (i) and (v) of Theorem~\ref{thm:energy}.
\end{theorem}
}
\begin{remark}
We remark that the conclusion of the theorem remains valid with no restriction on  $\xi$ other than $\xi\ge 0$, so the degenerate case   $\xi\equiv0$ is admissible.
\end{remark}

\begin{remark}[Rates in the strongly convergent regimes]\label{rem:rates-main}
In both cases of Theorem~\ref{thm:strong}, Theorem~\ref{thm:G} provides estimates of $\|x(t)-p\|$, where $p=P_S(v_\infty)$. In particular, if $v_\infty\in\interior S$, then $\|x(t)-v_\infty\|=\mathcal O(1/a(t))$.
\end{remark}

{
\begin{remark}[Nonsmooth functions in continuous time]\label{rem:moreau}
Let $f$ be proper, convex and lower semicontinuous with $S\ne\emptyset$, $\theta>0$, and let $f_\theta$ be its Moreau envelope. Then $f_\theta$ satisfies \eqref{eq:H0} and has the same minimizers and the same minimal value as $f$. Hence all the continuous-time results apply to \ref{eq:DIN} with $f_\theta$ in place of $f$. Writing $p(t)=\prox_{\theta f}(x(t))$, we have
\[
f(p(t))-\min f+\frac1{2\theta}\|x(t)-p(t)\|^2=f_\theta(x(t))-\min f .
\]
Thus $f(p(t))-\min f=\mathcal O(1/a(t))$, and $p(t)$ has the same weak (or strong) limit as $x(t)$.
\end{remark}
}

\subsection{Implicit discrete-time scheme for the nonsmooth case}
The implicit discrete scheme naturally extends the dynamical system to the non-smooth case, by replacing the gradient of $f$ with its subdifferential.\\
Suppose that $f:\HH \to \mathbb R\cup\{+\infty\}$ is a proper, convex, lower semicontinuous function with $S\ne\emptyset$, and consider its subdifferential
\[\partial f(x):= \{g\in\HH\;:\; f(x)-f(y)\leq \langle g\;,\;x-y\rangle ,\;\;\forall y\in\HH\}.\]
Let $h>0$ be a step size, let $(\gamma_k)$, $(\delta_k)$ be positive sequences and $(\xi_k)$ a sequence with $\xi_k\ge-\frac{h\delta_k}2$ (in particular $\xi_k\ge0$ is allowed). Set 
\[
a_k:=\gamma_k\delta_k, \;\; \sigma_k:=a_k+h\delta_k-a_{k+1},\;\;\lambda_k:=\frac{h(h\delta_k+\xi_k)}{\gamma_k+h} \;\; \hbox{ and }\;\;\theta_k=h\delta_k\xi_k+\tfrac12h^2\delta_k^2 .
\]
The discrete counterpart of \(\dot a(t) \le \delta(t)\) is $\sigma_k\ge0$, with $\sigma_k=0$ corresponding to the boundary case. {As in continuous time, it is enough to assume \eqref{eq:G-disc}: $\sum_k[-\sigma_k]_+/a_{k+1}<\infty$.} Starting from $(x_0,v_0)$ with $x_0\in\dom f$, the \emph{implicit {discrete} scheme} of \eqref{eq:1st-order} is
\begin{equation}\label{eq:S-main}
\begin{cases}
\frac1{h}(v_{k+1}-v_k) = -\delta_kg_{k+1} \;\hbox{ with }\; g_{k+1}\in\partial f(x_{k+1}),\\[2pt]
\frac1{h}(x_{k+1}-x_k)=\frac 1{\gamma_k}\,(v_{k+1}-x_{k+1})-\frac{\xi_k}{\gamma_k}\,g_{k+1}.
\end{cases}
\end{equation}
{which, by setting $\omega_k:=\xi_k+h\delta_k$ and $\rho_k:=\frac{h}{\gamma_k+h}$ (so that $\lambda_k=\omega_k\rho_k$), can be written as the following algorithm:
\begin{equation}\label{prox_SPk}
\begin{cases}
x_{k+1} = \prox_{\lambda_kf}\bigl(x_k+\rho_k(v_k-x_k)\bigr),\\[2pt]
v_{k+1} = \dfrac{\xi_k}{\omega_k}v_k - \dfrac{\delta_k\gamma_k}{\omega_k}\Bigl(x_k-\bigl(1+\dfrac{h}{\gamma_k}\bigr)x_{k+1}\Bigr).
\end{cases}
\end{equation}}
Given \(\xb\in S\), our Lyapunov analysis is based on the sequence \((\mathcal{E}_k)_{k\in\mathbb N}\), with
\[
\mathcal{E}_k:=a_k(F_k)+\frac12\|v_k-\xb\|^2.
\]
\begin{theorem}[Energy decrease and final form]\label{thm:schemes}
Assume {\eqref{eq:G-disc}}. Then the implicit scheme \eqref{eq:S-main} is well posed and satisfies 
\[
\mathcal{E}_{k+1}+\sigma_k\,\bigl(F_{k+1}\bigr)+\theta_k\|g_{k+1}\|^2\le \mathcal{E}_k ,
\]
with $\theta_k\ge h\delta_k\xi_k$ when $\xi_k\ge0$. No step-size condition is required. Moreover, when $v_0=x_0$, the auxiliary variable $v$ can be eliminated, which leads to the form \eqref{eq:Sp} of Theorem~\ref{thm:final-impl}.
\end{theorem}

{
\begin{theorem}[Weak convergence of iterates]\label{thm:C}
Assume \eqref{eq:G-disc}, $a_k\to\infty$, $\xi_k\ge0$ and, with $\Phi_k:=\prod_{j<k}(1+h/\gamma_j)$,
\begin{equation}\tag{A$_{\rm d}$}\label{eq:Ad}
\sup_{n\ge1}\frac1{\Phi_n^2}\sum_{k=0}^{n-1}\frac{h\,\Phi_k^2\,\xi_k}{\gamma_k\,a_k}<\infty .
\end{equation}
Then, for every $k$, $F_k\le\dfrac{\mathcal E^\star}{a_k}$, and $x_k\rightharpoonup x_\infty\in S$.
\end{theorem}

\begin{remark}
Condition \eqref{eq:Ad} is the discrete counterpart of \hypref{h:A1}{A}. By Lemma~\ref{lem:poids}(c), it holds whenever $\xi_k\le Ca_k$; it also allows $\xi_k/a_k$ to be unbounded on sets of small weight.
\end{remark}
}

{
\begin{theorem}[Strong convergence of the iterates]\label{thm:strong-d}
Assume \eqref{eq:G-disc}, $a_k\to\infty$, and suppose that one of the following holds:
\begin{itemize}
\item[(a)] \emph{(Hessian-dominated regime)} $\xi_k>0$ and $\sum_k\delta_k/\xi_k<\infty$;
\item[(b)] \emph{(nonempty interior)} $\interior S\ne\emptyset$ and $\xi_k\ge0$.
\end{itemize}
Then $\sum_k\delta_k\|g_{k+1}\|<\infty$, $v_k\to v_\infty$ and $x_k\to P_S(v_\infty)$ strongly.
\end{theorem}
}

\begin{remark}[Perturbations and inexact computations]\label{rem:pert-main}
The results are stable under integrable perturbations. Theorem~\ref{thm:pert} treats a perturbation $e\in L^1$ of the continuous dynamics, and Theorem~\ref{thm:pert-d} a sequence of errors with $\sum_k\|e_k\|<\infty$ in the proximal scheme, which covers inexact proximal computations. Under the corresponding assumptions, the value estimates and the weak and strong convergence are preserved, as well as the $o$ rates of Theorems~\ref{thm:o}, \ref{thm:o-int} and~\ref{thm:o-int-d}.
\end{remark}

\subsection{The profile \texorpdfstring{$\alpha(t)=\alpha/t$ with $\alpha>1$}{alpha(t)=alpha/t}}

Set 
\[
\gamma (t)=t/(\alpha-1),\; \xi (t)=\gamma (t)\beta (t)\;\hbox{ and }\;w (t)=b (t)-\dot\beta (t)-\frac{\beta (t)}{t}.
\] 
Then $\dot a (t) \le\delta (t) \iff(\alpha-3)w (t)-t\dot w (t)\ge0$ and {$\xi/a$ bounded} $\iff\frac{\beta (t)}{tw (t)}$ bounded (Section~\ref{app:profile}). \\
For $\beta (t)\equiv\beta_0$ constant and $w (t)=\kappa t^{\alpha-3}$ (the equality case $\dot a (t)=\delta (t)$), the results above give the following coverage.

\begin{center}
\begin{tabular}{@{}lll@{}}
\toprule
Result & $\beta_0=0$ & $\beta_0>0$\\
\midrule
Trajectories (Thms.~\ref{thm:A}, \ref{thm:strong}(a)) & all $\alpha>1$ & all $\alpha>1$ (strongly if $\alpha<2$)\\
Iterates of the implicit scheme (Thms.~\ref{thm:C}, \ref{thm:strong-d}(a)) & all $\alpha>1$ & all $\alpha>1$\\
Iterates, $\alpha>3$ (Thm.~\ref{thm:D}) & $\alpha>3$ & $\alpha>3$\\
\bottomrule
\end{tabular}
\end{center}

{
{
\begin{theorem}[From $\mathcal O$ to $o$: proximal iterates]\label{thm:o-d}
Under the assumptions of Theorem~\ref{thm:impl}, set $p_k=h\delta_k+\xi_k-\xi_{k-1}$. Assume $\xi_k\ge0$, $a_k\to\infty$, $\inf_k\gamma_k>0$ and, for some $\varepsilon,C>0$ (the pointwise conditions for all $k$ large),
\[
{p_k\ge0,\quad\sum_k\frac{[\varepsilon p_k-\sigma_k]_+}{a_{k+1}}<\infty},\qquad\gamma_kp_{k+1}-\gamma_{k-1}p_k\le Ch\,p_k,\qquad(\gamma_k-\gamma_{k-1})^2\le h\gamma_{k-1}.
\]
Then $\sum_kp_kF_{k+1}<\infty$, $\sum_k\gamma_{k-1}\|x_{k+1}-x_k\|^2<\infty$ and
\[
\|x_k-x_{k-1}\|=o\Bigl(\frac h{\gamma_{k-1}}\Bigr),\qquad F_k=o\Bigl(\frac h{\gamma_{k-1}p_k}\Bigr).
\]
\end{theorem}
}
}

{
\begin{theorem}[$o$ rates for the iterates without strict margin]\label{thm:o-int-d}
Under the assumptions of Theorem~\ref{thm:impl}, suppose that $a_k\to\infty$, $\inf_k\gamma_k>0$ and, for some $C>0$ and all $k$ large, $0\le\xi_k\le Ca_k$ and $\xi_{k+1}-\xi_k\le Ch\delta_k$. Assume moreover that $\interior S\ne\emptyset$, or that $\sum_k\delta_k(F_{k+1})<\infty$. Then $\sum_k\gamma_k\|x_{k+1}-x_k\|^2<\infty$ and
\[
F_k=o\Bigl(\frac1{a_k}\Bigr),\qquad\Bigl\|\frac{\gamma_{k-1}}h(x_k-x_{k-1})+\xi_{k-1}g_k\Bigr\|\to0 .
\]
If in addition $\xi_k\le Ch\delta_k$, then $\|x_k-x_{k-1}\|=o\bigl(h/\gamma_{k-1}\bigr)$.
\end{theorem}
}

\begin{remark}[Relation to \cite{JR,BFN}]\label{rem:relation}
For $\xi  \equiv 0$, Theorem~\ref{thm:A} contains the convergence of trajectories of the borderline Nesterov equation (after the time change of Remark~\ref{rq:temps}). The novelty lies in the Hessian damping ($\xi\ne0$), the general viscous damping $\gamma(t)$, and the nonsmooth implicit scheme.
\end{remark}

\subsection{The critical case \texorpdfstring{$\alpha=3$}{alpha=3} with Hessian damping}

The general results apply in particular to the critical case. Let $b\equiv1$ and let $\beta\ge0$ be constant.

\begin{corollary}[Critical case $\alpha=3$]\label{thm:critical}\leavevmode
\begin{itemize}
\item[(i)] \emph{(Trajectories)} Under \eqref{eq:H0}, every solution of
\[
\ddot x+\frac3t\,\dot x+\beta\,\nabla^2f(x)\,\dot x+\nabla f(x)=0
\]
converges weakly to a minimizer and $F(t)=\mathcal O(1/t^2)$.
\item[(ii)] \emph{(Proximal iterates)} Let $f$ be proper, convex and lower semicontinuous with $S\ne\emptyset$, and let $h>0$. Given $x_0,x_1\in\dom f$ and $g_1\in\partial f(x_1)$, let $(x_k)$ be generated for $k\ge1$ by
\[
x_{k+1}=\prox_{\frac{h(h+\beta)k}{k+3}f}\Bigl(x_k+\frac k{k+3}\bigl(x_k-x_{k-1}+h\beta\,g_k\bigr)\Bigr),
\]
where, for $k\ge2$, $g_k\in\partial f(x_k)$ is given by the previous proximal step. Then $(x_k)$ converges weakly to a minimizer and $F_k=\mathcal O(1/k^2)$.
\item[(iii)] \emph{(Nonempty interior)} If $\interior S\ne\emptyset$, the convergence in (i) and (ii) is strong and
\[
F(t)=o\Bigl(\frac1{t^2}\Bigr),\quad\|\dot x(t)\|=o\Bigl(\frac1t\Bigr),\qquad F_k=o\Bigl(\frac1{k^2}\Bigr),\quad\|x_k-x_{k-1}\|=o\Bigl(\frac1k\Bigr).
\]
\end{itemize}
\end{corollary}

The weak convergence and the $\mathcal O$ rates are proved in Corollaries~\ref{cor:alpha3} and~\ref{cor:alpha3-d}, and the $o$ rates in Corollary~\ref{cor:alpha3-o}. The strong convergence follows from Theorems~\ref{thm:strong}(b) and~\ref{thm:strong-d}(b).

\section{Structure of the system}\label{sec:lyap}

This section shows how the three functions $(\gamma,\xi,a)$ determine the coefficients of the system, and derives the basic estimates under the single condition \eqref{eq:H}.

\subsection{Lyapunov function and choice of the coefficients}\label{sec:lyap-deriv}

We consider \ref{eq:DIN} for $t\ge t_0>0$, where $\alpha,\beta,b$ are continuous on $[t_0,+\infty)$. For $z\in S$ we look for a Lyapunov function of the form {\eqref{equ1}},
where $a,\gamma,\xi$ {are} of class $\mathcal{C}^1$, $a>0$ and $\gamma>0$. We write $\mathcal{E}=\mathcal{E}_{\xb}$. {Our guide is to make $\mathcal{E}_z$ nonincreasing up to an integrable perturbation, which leads} to the choice of coefficients.

\paragraph{Computing the derivative.} With the notation above,
\[
\dot{\mathcal{E}}_z=\dot a\,F+a\langle\nf(x),\dot x\rangle+\langle\dot v,v-z\rangle,\qquad
\dot v=(1+\dot\gamma)\dot x+\gamma\ddot x+\dot\xi\,\nf(x)+\xi\nabla^2f(x)\dot x .
\]
Replacing $\ddot x$ using \ref{eq:DIN}, we obtain
\begin{equation}\label{eq:vdot}
\dot v=(\dot\gamma+1-\gamma\alpha)\dot x+(\dot\xi-\gamma b)\nf(x)+(\xi-\gamma\beta)\nabla^2 f(x)\dot x .
\end{equation}
{\paragraph{Choice of the coefficients.} We impose directly the conditions of \eqref{eq:H} which cancel the terms in $\dot x$ and in $\nabla^2f(x)\dot x$ in \eqref{eq:vdot}, namely $\dot\gamma-\gamma\alpha=-1$ and $\xi=\gamma\beta$. Setting $\delta:=\gamma b-\dot\xi$, we obtain
\begin{eqnarray}
\dot v &=& -\delta\nf(x), \label{eq:sys1}\\
\dot{\mathcal{E}}_z &=& \dot a\,F+(a-\gamma\delta)\langle\nf(x),\dot x\rangle-\delta\langle\nf(x),x-z\rangle-\delta\,\xi\,\|\nf(x)\|^2 . \label{eq:dEraw}
\end{eqnarray}
The second term vanishes when $a=\gamma\delta$. We then obtain on $(t_0,+\infty)$}
\begin{equation}\label{eq:dEexact}
\dot{\mathcal{E}}_z=(\dot a-\delta)\,F-\delta\bigl(\langle\nf(x),x-z\rangle-F\bigr)-\delta\,\xi\,\|\nf(x)\|^2 .
\end{equation}
By convexity of $f$, we have $\langle\nf(x),x-z\rangle\ge F$. Also $\delta=a/\gamma>0$; hence the middle term is nonpositive, and
\begin{equation}\label{eq:star}
\dot{\mathcal{E}}_z+\delta\,\xi\,\|\nf(x)\|^2+(\delta-\dot a)\,F\le0 .
\end{equation}
{Under \eqref{eq:H}, the positive part of $(\dot a-\delta)F$ is controlled by the energy itself.} The equality case $\dot a=\delta$ is the boundary of this class: it gives the fastest rates for a given $\gamma$, and it is where arguments based on a strict inequality fail; it is included in all the results below.

\begin{remark}\label{rem:coefs}
\begin{enumerate}
\item In the boundary case, $a=\gamma\delta$ and $\dot a=\delta$ give $\dot a=a/\gamma$, hence
\[
a(t)=K\exp\!\Bigl(\int_{t_0}^t\frac{d\tau}{\gamma(\tau)}\Bigr)\;\;\hbox{and}\;\;\delta(t)=\frac{a(t)}{\gamma(t)} .
\]
{In general, \eqref{eq:H} gives $a(t)\le C_a\exp\bigl(\int_{t_0}^t d\tau/\gamma(\tau)\bigr)$ for some $C_a>0$.}
\item The condition  $\dot\gamma=\alpha\gamma-1$ in \eqref{eq:H}  gives
\[
\gamma(t)=\gamma_0\exp\!\Bigl(\int_{t_0}^t\alpha(\tau)d\tau\Bigr)-\int_{t_0}^t\exp\!\Bigl(\int_\tau^t\alpha(s)ds\Bigr)d\tau .
\]
\end{enumerate}
\end{remark}

\subsection{First-order form}

Conversely, all the coefficients in  \ref{eq:DIN} can be read off $\gamma, \xi$ and $a$ as follows:
\begin{equation*}\label{eq:coef}
\alpha=\frac{\dot\gamma+1}{\gamma},\qquad \beta=\frac{\xi}{\gamma},\qquad b=\frac{\delta+\dot\xi}{\gamma},\qquad \delta=\frac a\gamma .
\end{equation*}
Under condition \eqref{eq:H}, the system \ref{eq:DIN} becomes \eqref{eq:sys2},
which can be abbreviated as follows:
\begin{equation}\label{eq:sys2b}
\frac d{dt}(\gamma\dot x)(t)+\dot x(t)+\frac d{dt}\bigl(\xi\nabla f(x)\bigr)(t)+\delta(t)\nabla f(x(t))=0.
\end{equation}

\begin{proposition}[First-order form]\label{prop:premier-ordre}
A function $x\in{\mathcal{C}^1([t_0,\infty);\HH)}${, with $\dot x$ locally absolutely continuous,} solves \eqref{eq:sys2} {almost everywhere} if and only if $(x,v)\in \mathcal{C}^1([t_0,\infty))^2$ solves the first order system \eqref{eq:1st-order}.
\end{proposition}

\begin{proof}
Let {$x$} solve \eqref{eq:sys2} and set $v=x+\gamma\dot x+\xi\nf(x)$. Differentiating {almost everywhere}, we have
\[
\dot v=(1+\dot\gamma)\dot x+\gamma\ddot x+\dot\xi\,\nf(x)+\xi\nabla^2f(x)\dot x .
\]
Multiplying \eqref{eq:sys2} by $\gamma$ gives 
$$\gamma\ddot x=-(1+\dot\gamma)\dot x-\xi\nabla^2f(x)\dot x-(\delta+\dot\xi)\nf(x).$$ 
Substituting, the terms in $\dot x$ and in $\nabla^2f(x)\dot x$ cancel and only $\dot v=-\delta\nf(x)$ remains. {Thus $v$ is locally absolutely continuous with a continuous derivative almost everywhere, so $v\in\mathcal C^1$.} The second equation is the definition of $v$ solved for $\dot x$ as follows $\gamma\dot x=v-x-\xi\nf(x)$.

Conversely, let $x,v\in \mathcal{C}^1([t_0,\infty))$ be a solution of \eqref{eq:1st-order}. The second equation gives 
$$\dot x=\frac1\gamma\bigl(v-x-\xi\nf(x)\bigr),$$ 
{whose right-hand side is locally Lipschitz continuous. Hence $x\in\mathcal C^1$ and $\dot x$ is locally absolutely continuous.} 

The same equation shows that $v=x+\gamma\dot x+\xi\nf(x)$. Differentiating this relation and inserting $\dot v=-\delta\nf(x)$, we obtain 
$$\gamma\ddot x+(1+\dot\gamma)\dot x+\xi\nabla^2f(x)\dot x+(\delta+\dot\xi)\nf(x)=0,$$
 and dividing by $\gamma$ we recover \eqref{eq:sys2}.
\end{proof}

In this form the term $\nabla^2f(x)\dot x$ no longer appears, so the discretization (Section~\ref{sec:disc}) involves gradients only. Since $\nabla f$ is Lipschitz on bounded sets, the right-hand side of \eqref{eq:1st-order} is continuous in $t$ and Lipschitz in $(x,v)$ on bounded sets. Using Proposition \ref{prop:exist1} in the Appendix, we justify existence of a  unique global solution of  \eqref{eq:1st-order}.  By {Theorem~\ref{thm:energy}(v)} below, $x$, $v$ and $\nabla f(x)$ stay bounded on the existence interval, so the solution is global.

{
\subsection{Proof of Theorem~\ref{thm:energy}}\label{sec:borne}
\begin{proof}
Let $x$ be the maximal solution, set $\varrho:=[\dot a-\delta]_+/a$ and
\[
\mathcal D:=[\delta-\dot a]_+F+\delta\bigl(\langle\nf(x),x-z\rangle-F\bigr)+\delta\xi\|\nf(x)\|^2\ge0 .
\]
The identity \eqref{eq:dEexact} reads
\begin{equation}\label{eq:energy-ineq}
\dot{\mathcal E}_z+\mathcal D=[\dot a-\delta]_+F=\varrho\,aF\le\varrho\,\mathcal E_z .
\end{equation}
{Put $I(t):=\int_{t_0}^t\varrho\,ds$. Then $\frac d{dt}\bigl(e^{-I}\mathcal E_z\bigr)=e^{-I}\bigl(\dot{\mathcal E}_z-\varrho\,\mathcal E_z\bigr)\le-e^{-I}\mathcal D\le0$, so that $\mathcal E_z(t)\le e^{I(t)}\mathcal E_z(t_0)$.} Hence $\mathcal E_z$ is bounded, and so is $aF$. Therefore $[\dot a-\delta]_+F=\varrho\,aF$ is integrable, that is $\mathcal E_z^\star<\infty$. Integrating the equality in \eqref{eq:energy-ineq} gives
\[
\mathcal E_z(t)+\int_{t_0}^t\mathcal D\,ds\le\mathcal E_z^\star\qquad(t\ge t_0),
\]
which yields (i)--(iv) and the bound on $\|v-z\|$. Moreover, $t\mapsto\mathcal E_z(t)-\int_{t_0}^t[\dot a-\delta]_+F\,ds$ is nonincreasing and bounded from below, so $\mathcal E_z(t)$ has a limit.

(v) Set $r(t)=\|x(t)-z\|$ and $C=\sqrt{2\mathcal E_z^\star}$. Taking the scalar product of $v-z=(x-z)+\gamma\dot x+\xi\nf(x)$ with $x-z$, and using $\xi\ge0$, $\langle\nf(x),x-z\rangle\ge0$ and $\|v-z\|\le C$, we get $r^2+\gamma\langle\dot x,x-z\rangle\le Cr$. Hence $\dot r\le(C-r)/\gamma$ where $r>0$. Let $m=\max\{r(t_0),C\}$ and suppose $r(t_1)>m$ for some $t_1>t_0$. Put $t^*=\sup\{t\in[t_0,t_1]:\,r(t)\le m\}$; then $r(t^*)=m$ and $\dot r<0$ on $(t^*,t_1]$, so that $r(t_1)<m$, a contradiction. Hence $r\le m$. Thus $x$, $v$ and $\nf(x)$ are bounded; the right-hand side of \eqref{eq:1st-order} is bounded along the solution, so the maximal solution is global.

If $a(t)\to\infty$, then $f(x(t))\to\fb$ by (i). Since $f$ is weakly lower semicontinuous, every weak cluster point of $x(t)$ belongs to $S$.
\end{proof}}

\section{Weak convergence of trajectories}\label{sec:traj}

{We first prove the weak convergence of every trajectory to a minimizer (Theorem~\ref{thm:A}), by means of a linear identity inspired by the proof of Jang and Ryu~\cite{JR} for the Nesterov ODE; it includes the boundary case $\dot a=\delta$. A perturbed energy then gives, under the margin condition, the velocity estimate and the $o(\cdot)$ rates of Theorem~\ref{thm:o}.}

\subsection{A linear identity and a weighted limit lemma}

For $z_1,z_2\in S$ and $t\geq t_0$, we set
\[
D(t):=\tfrac12\|x(t)-z_1\|^2-\tfrac12\|x(t)-z_2\|^2,\;\; H(t):=E_{z_1}(t)-E_{z_2}(t) \; \hbox{ and }\; R(t):=\xi(t)\langle\nf(x(t)),z_2-z_1\rangle .
\]
For simplicity, we often omit the variable $(t)$.
\begin{lemma}[Key identity]\label{lem:cle}
For every $t\ge t_0$, $\ \gamma\dot D+D=H-R$.
\end{lemma}

\begin{proof}
Expanding the squares, the terms $\frac12\|x\|^2$ cancel in $D$ and
\[
D=\langle x,z_2-z_1\rangle+c \;\hbox{ where }\; c=\tfrac12\bigl(\|z_1\|^2-\|z_2\|^2\bigr).
\]
In $H=E_{z_1}-E_{z_2}$ the term $a\,(F)$, which do not depend on $z$, cancel, and so do the term $\frac12\|v\|^2$; so that
\; $
H=\tfrac12\|v-z_1\|^2-\tfrac12\|v-z_2\|^2=\langle v,z_2-z_1\rangle+c
$,\;
{with the same $c$.}

Subtracting $H$ and $D$, we get 
\[
H-D=\langle v-x,z_2-z_1\rangle.
\] 
Now $v-x=\gamma\dot x+\xi\nf(x), R=\xi\langle\nf(x),z_2-z_1\rangle$ and $\langle\dot x,z_2-z_1\rangle=\dot D$, we deduce $H-D=\gamma\dot D+R$.
\end{proof}

Set $\Phi(t):=\exp\bigl(\int_{t_0}^t ds/\gamma(s)\bigr)$, then $\dot\Phi=\Phi/\gamma$. {From $\dot a\le a/\gamma+[\dot a-\delta]_+$ we get $(\ln(a/\Phi))'\le[\dot a-\delta]_+/a$, hence $a(t)\le C_a\Phi(t)$ for some constant $C_a>0$}. So, for $t\to +\infty$, if $a(t)\to\infty$, then $\Phi(t)\to\infty$.

\begin{lemma}[Weighted limit]\label{lem:pondere}
Suppose $\displaystyle\int_{t_0}^\infty \frac1{\gamma} dt=\infty$, $D\in\mathcal{C}^1([t_0,\infty))$ and $\gamma\dot D+D=Q_1+Q_2$ with $\displaystyle\lim_{t\to\infty}Q_1(t)=\ell$ and $\displaystyle\lim_{t\to\infty}\frac1{\Phi(t)}\int_{t_0}^t\frac{\Phi|Q_2|}\gamma\,ds =0$. Then $\displaystyle\lim_{t\to\infty}D(t)=\ell$.
\end{lemma}

\begin{proof}
Since $\dot\Phi=\Phi/\gamma$, $\frac{d}{dt}(\Phi D)=\frac\Phi\gamma(D+\gamma\dot D)=\frac\Phi\gamma(Q_1+Q_2)$. Integrating and dividing by $\Phi(t)$, we get
\begin{equation}\label{eq:w-lim1}
D(t)=\frac{\Phi(t_0)D(t_0)}{\Phi(t)}+\frac1{\Phi(t)}\int_{t_0}^t\frac{\Phi Q_1}\gamma\,ds+\frac1{\Phi(t)}\int_{t_0}^t\frac{\Phi Q_2}\gamma\,ds .
\end{equation}
The first term in \eqref{eq:w-lim1} tends to $0$, because $\Phi\to\infty$, and the last one has at most an absolute value that also tends towards  to $0$ because of the assumption $\Phi(t)^{-1}\int_{t_0}^t\Phi|Q_2|/\gamma\,ds\to0$. For the middle term, $\int_{t_0}^t\Phi/\gamma\,ds=\Phi(t)-1$ lets us write it as
\begin{equation}\label{eq:w-lim2}
\frac1{\Phi(t)}\int_{t_0}^t\frac{\Phi Q_1}\gamma\,ds= \frac{\ell}{\Phi(t)}\int_{t_0}^t\frac{\Phi }\gamma\,ds + \frac1{\Phi(t)}\int_{t_0}^t\frac{\Phi (Q_1-\ell)}\gamma\,ds =
\ell\,\frac{\Phi(t)-1}{\Phi(t)}+\frac1{\Phi(t)}\int_{t_0}^t\frac{\Phi\,(Q_1-\ell)}\gamma\,ds .
\end{equation}
The first term in \eqref{eq:w-lim2} converges to $\ell$. Since $\lim_{t\to\infty}Q_1(t)=\ell$, for any given $\varepsilon>0$, we can choose $T > t_0$ such that $|Q_1(s)-\ell|\le\varepsilon$ for all $s \ge T$. Consequently, 
since
\[
\left| \frac1{\Phi(t)}\int_{T}^t\frac{\Phi\,(Q_1-\ell)}\gamma\,ds\right| \le \frac1{\Phi(t)}\int_{T}^t\frac{\Phi\,\left|Q_1-\ell\right|}\gamma\,ds\le  \frac{\varepsilon}{\Phi(t)}\int_{T}^t\frac{\Phi}\gamma\,ds =  \frac{\varepsilon(\Phi(t)-\Phi(T))}{\Phi(t)} \le \varepsilon,
\]
while the integral over $[t_0,T]$ is a constant $c_T$ independent of $t$. Thus, the absolute value of the second term in \eqref{eq:w-lim2} is at most $\varepsilon + c_T/\Phi(t)$, whose $\limsup$ as $t \to \infty$ is at most $\varepsilon$. Since $\varepsilon > 0$ is arbitrary, this term vanishes, implying that the middle term in \eqref{eq:w-lim1} tends to $\ell$, and consequently $D(t)$ tends to $ \ell$ as $t \to \infty$.
\end{proof}

\subsection{Proof of Theorem~\ref{thm:A}}\label{subseq:proof-th21}

\begin{proof}[Proof of Theorem~\ref{thm:A}]
{By Theorem~\ref{thm:energy}(v), $x$ is bounded and every weak cluster point of $x(t)$ belongs to $S$; at least one such point exists.} It remains to show that this weak cluster point is unique. To this end, let $z_1, z_2$ be two weak cluster points of $x(t)$, and let $D$, $H$, and $R$ be defined as in Lemma~\ref{lem:cle}. {By Theorem~\ref{thm:energy}, the energies $\mathcal E_{z_1}$ and $\mathcal E_{z_2}$ have limits;} consequently, $H(t) \to H_\infty \in \R$ as $t \to \infty$. We first establish that $D(t)$ converges by applying Lemma~\ref{lem:pondere} to the differential equation $\gamma\dot{D} + D = H - R$.

\emph{Under \hypref{h:A2}{A$'$}.} Since $R=\langle\xi\nf(x),z_2-z_1\rangle$ is the scalar product of the weakly vanishing vector $\xi\nf(x(t))$ with a fixed vector, so $R\to0$. 
Setting  in Lemma~\ref{lem:pondere} $Q_1 = H - R$, which tends to $H_\infty$ as $t \to \infty$, and $Q_2 = 0$, we obtain $D(t) \to H_\infty$ as $t \to \infty$.

\emph{Under \hypref{h:A1}{A}.} Setting in Lemma~\ref{lem:pondere}  $Q_1=H$ and $Q_2=-R$, we need to prove that $\Phi(t)^{-1}\int_{t_0}^t\Phi|R|/\gamma\,ds\to0$. Let $G=\delta\xi\|\nf(x)\|^2$, which is integrable by {Theorem~\ref{thm:energy}(iv)}. 

Suppose $\xi\neq 0$, since  $\xi=0$  is self-evident, then we have $\xi\|\nf(x)\|=\sqrt G\sqrt{\xi/\delta}$, and since $\gamma^2\delta=\gamma a$, we obtain
\[
\frac{\Phi|R|}{\gamma}\le\|z_2-z_1\|\,\frac{\Phi\,\xi\|\nf(x)\|}{\gamma}=\|z_2-z_1\|\,\sqrt G\,\Bigl(\frac{\Phi^2\xi}{\gamma a}\Bigr)^{1/2}.
\]
 For $T\ge t_0$ the Cauchy--Schwarz inequality on $[T,t]$ gives
\[
\int_T^t\frac{\Phi|R|}\gamma\,ds\le\|z_2-z_1\|\Bigl(\int_T^\infty G\,ds\Bigr)^{1/2}\Bigl(\int_{t_0}^t\frac{\Phi^2\xi}{\gamma a}\,ds\Bigr)^{1/2}.
\]
{By \hypref{h:A1}{A}, there is $C>0$ such that $\int_{t_0}^t\Phi^2\xi/(\gamma a)\,ds\le C\,\Phi(t)^2$ for $t$ large. Adding the integral over $[t_0,T]$, equal to a constant $c_T$, we obtain
\[
\frac1{\Phi(t)}\int_{t_0}^t\frac{\Phi|R|}\gamma\,ds\le\frac{c_T}{\Phi(t)}+\|z_2-z_1\|\sqrt{C}\Bigl(\int_T^\infty G\,ds\Bigr)^{1/2}.
\]}
Letting first $t\to\infty$ and then $T\to\infty$ (the tail of a convergent integral tends to $0$), the left-hand side tends to $0$, and Lemma~\ref{lem:pondere} gives $D(t)\to H_\infty$.
Thus, in both cases, as $t\to\infty$, $D(t)$ has the limit $H_\infty$. Now $x\mapsto \langle x,z_2-z_1\rangle+c$ is an affine continuous function of $x$, hence it passes to the limit along weakly convergent sequences. 

Since $z_1$ is weak cluster points of $x(t)$, there is a sequence $(t_k)$ such that $x(t_k)\rightharpoonup z_1$, then
\[
H_\infty=\lim_kD(t_k)=\langle z_1,z_2-z_1\rangle+\tfrac12\bigl(\|z_1\|^2-\|z_2\|^2\bigr)=-\tfrac12\|z_1-z_2\|^2.
\]
Similarly, for $z_2$, there is a sequence $(s_k)$ such that $x(s_k)\rightharpoonup z_2$, and $H_\infty=+\tfrac12\|z_1-z_2\|^2$. Hence $\|z_1-z_2\|^2=0$. We conclude, the  trajectory $x(t)$ has a unique weak cluster point $x_\infty$, hence converges weakly to it.
\end{proof}

{
\subsection{Proof of Theorem~\ref{thm:o}}
{For $\eta>0$, we set}
\[
\gamma_\eta=(1+\eta)\gamma,\quad \xi_\eta=(1+\eta)\xi,\quad \delta_\eta=(1+\eta)\delta,\quad a_\eta=(1+\eta)^2a+\eta(1+\eta)\xi =\gamma_\eta\delta_\eta+\eta\xi_\eta.
\]
Consider  the Lyapunov function 
\[
\mathcal{E}_{z,\eta} :=a_\eta\bigl(F\bigr)+\tfrac12\|v_\eta-z\|^2+\tfrac\eta2\|x-z\|^2 , \;\; \hbox{ where }\;\; v_\eta=x+\gamma_\eta\dot x+\xi_\eta\nf(x).
\]
For the profile $\alpha/t$, $\mathcal{E}_{z,\eta}$ coincides, up to normalization, with the energy of \cite{ACFR} {(see Proposition~\ref{prop:dico})}.

\begin{lemma}\label{lem:perturbe}
Set $u=x-z$. Then
\[
\frac d{dt}\mathcal{E}_{z,\eta}=\dot a_\eta F-\delta_\eta\langle\nf,u\rangle-\eta\gamma_\eta\|\dot x\|^2-\delta_\eta\xi_\eta\|\nf\|^2\le(\dot a_\eta-\delta_\eta)F-\eta\gamma_\eta\|\dot x\|^2-\delta_\eta\xi_\eta\|\nf\|^2 .
\]
\end{lemma}
\begin{proof}
Differentiating  the function $\mathcal{E}_{z,\eta}$, we have
 \begin{equation}\label{eq:ez1}
 \frac d{dt}\mathcal{E}_{z,\eta}=\dot a_\eta F+a_\eta\langle\nf,\dot x\rangle+\langle\dot v_\eta,v_\eta-z\rangle+\eta\langle u,\dot x\rangle.
\end{equation}
Applying \eqref{eq:vdot} to $(\gamma_\eta, \xi_\eta)$ and using the relations $\dot{\gamma} - \gamma\alpha = -1$ and $\xi_\eta = \gamma_\eta\beta$, we obtain
\[
\begin{array}{l}
\dot\gamma_\eta+1-\gamma_\eta\alpha=(1+\eta)(\dot\gamma-\gamma\alpha)+1=-\eta; \\ \\
\dot\xi_\eta-\gamma_\eta b=-(1+\eta)(\gamma b-\dot\xi)=-\delta_\eta.
\end{array}
\]
 Thus 
 \[
 \dot v_\eta=-\eta\,\dot x-\delta_\eta\nf(x). 
 \]
 Now, with $v_\eta-z=u+\gamma_\eta\dot x+\xi_\eta\nf(x)$, we get
\[
\langle\dot v_\eta,v_\eta-z\rangle=-\eta\langle\dot x,u\rangle-\eta\gamma_\eta\|\dot x\|^2-\eta\xi_\eta\langle\dot x,\nf\rangle
-\delta_\eta\langle\nf,u\rangle-\delta_\eta\gamma_\eta\langle\nf,\dot x\rangle-\delta_\eta\xi_\eta\|\nf\|^2 .
\]
Substituting this expression into \eqref{eq:ez1}, we deduce  the equality. The inequality follows from $\langle\nf,u\rangle\ge F$ and $\delta_\eta>0$.
\end{proof}

\begin{proof}[Proof of Theorem~\ref{thm:o}]
(i) Put $\varepsilon'=\min\{\varepsilon,1/2\}$ and $\eta=\varepsilon'/(1-\varepsilon')$. Since $\gamma b=\delta+\dot\xi$, we have $\dot a_\eta-\delta_\eta=(1+\eta)^2\bigl(\dot a+\varepsilon'\gamma b-\delta\bigr)$, and
\[
[\dot a+\varepsilon'\gamma b-\delta]_+\le\Bigl(1-\frac{\varepsilon'}\varepsilon\Bigr)[\dot a-\delta]_++\frac{\varepsilon'}\varepsilon\,[\dot a+\varepsilon\gamma b-\delta]_+ .
\]
By \eqref{eq:H} and \hypref{h:M}{M}, the right-hand side divided by $a$ is integrable. Since $aF$ is bounded (Theorem~\ref{thm:energy}(i)), $[\dot a_\eta-\delta_\eta]_+F$ is integrable. Lemma~\ref{lem:perturbe} gives $\dot{\mathcal E}_{z,\eta}+\eta\gamma_\eta\|\dot x\|^2\le[\dot a_\eta-\delta_\eta]_+F$. As $\mathcal E_{z,\eta}\ge0$, we conclude that $\int_{t_0}^\infty\gamma\|\dot x\|^2dt<\infty$.

(ii) Let $e:=[\dot a+\varepsilon\gamma b-\delta]_+$. The energy identity \eqref{eq:dEexact} gives $\dot{\mathcal E}_z\le(\dot a-\delta)F\le eF-\varepsilon\gamma bF$. Here $eF=(e/a)\,aF$ is integrable and $\mathcal E_z\ge0$, hence $\int^\infty\gamma bF\,dt<\infty$.

Since $\alpha=(1+\dot\gamma)/\gamma$, $\beta=\xi/\gamma$, multiplying \ref{eq:DIN} by $\gamma^2$ and taking the scalar product with $\dot x$ gives, for $W:=\frac{\gamma^2}2\|\dot x\|^2+\gamma^2bF\ge0$,
\[
\dot W=-\gamma\|\dot x\|^2-\gamma\xi\,\langle\nabla^2f(x)\dot x,\dot x\rangle+F\,\frac d{dt}\bigl(\gamma^2b\bigr).
\]
The second term is nonpositive by convexity. Hence, by the second condition,
\[
\dot W+\gamma\|\dot x\|^2\le C\,\gamma bF .
\]
{Let $t_1\ge t_0$ be such that the two conditions hold for $t\ge t_1$. The right-hand side is integrable on $[t_1,\infty)$. Hence the locally absolutely continuous function
\[
G(t):=W(t)-C\int_{t_1}^t\gamma bF\,ds
\]
satisfies $\dot G\le-\gamma\|\dot x\|^2\le0$ for almost every $t\ge t_1$, so it is nonincreasing. It is also bounded from below, since $W\ge0$ gives $G(t)\ge-C\int_{t_1}^\infty\gamma bF\,ds$. Therefore $G(t)$ has a finite limit, and so $W(t)=G(t)+C\int_{t_1}^t\gamma bF\,ds$ has a limit $\ell\ge0$. Moreover, integrating $\dot G\le-\gamma\|\dot x\|^2$ shows that $\int_{t_1}^\infty\gamma\|\dot x\|^2dt<\infty$.} Now
\[
\int^\infty\frac W\gamma\,dt=\frac12\int^\infty\gamma\|\dot x\|^2dt+\int^\infty\gamma bF\,dt<\infty .
\]
{On the other hand, $a\le C_a\Phi$ by \eqref{eq:H}, so $a\to\infty$ implies $\int^\infty dt/\gamma=\infty$.} Hence $\ell=0$, and both terms of $W$ tend to $0$.
\end{proof}
}

{
\subsection{Proof of Theorem~\ref{thm:o-int}}
\begin{proof}
First, $\int^\infty\delta F\,dt<\infty$ when $\interior S\ne\emptyset$: if $\bar B(z_0,\rho)\subset S$, convexity gives $\langle\nf(x),x-z_0\rangle-F\ge\rho\|\nf(x)\|$, so that $\delta\|\nf(x)\|$ is integrable by {Theorem~\ref{thm:energy}(iii)}; then $F\le\|\nf(x)\|\,\|x-z_0\|$, where $x$ is bounded by {Theorem~\ref{thm:energy}(v)}.

Set $w:=v-x=\gamma\dot x+\xi\nf(x)$ and $\mathcal W:=(a+\xi)F+\frac12\|w\|^2$. Since $\dot w=-\delta\nf(x)-\dot x$ and $\delta\gamma=a$, a direct computation gives
\[
\dot{\mathcal W}=(\dot a+\dot\xi)\,F-\gamma\|\dot x\|^2-\delta\xi\|\nf(x)\|^2 .
\]
Now $(\dot a+\dot\xi)F\le(1+C)\,\delta F+[\dot a-\delta]_+F$. The first term is integrable, and so is the second one, since $aF$ is bounded and $[\dot a-\delta]_+/a\in L^1$. Hence $\mathcal W$ has a limit and $\int^\infty\gamma\|\dot x\|^2dt<\infty$. Moreover $\xi/\gamma\le C\delta$, so that
\[
\frac{\mathcal W}\gamma\le(1+C)\,\delta F+\gamma\|\dot x\|^2+C\,\delta\xi\|\nf(x)\|^2\in L^1 .
\]
Since $a\to\infty$ and $a\le C_a\Phi$, one has $\int^\infty dt/\gamma=\infty$. Hence $\mathcal W\to0$, which gives the first two limits. Finally, $x$ is bounded and $\nf$ is Lipschitz on bounded sets, so $\|\nf(x)\|^2\le 2LF$ for some $L>0$. If $\xi^2\le Ca$, then $\xi^2\|\nf(x)\|^2\le2LC\,aF\to0$, and therefore $\gamma\|\dot x\|\to0$.
\end{proof}
}

\section{Strong convergence  of trajectories}\label{sec:hessdom}

Theorem~\ref{thm:A} requires {\hypref{h:A1}{A} (true if $\xi=\mathcal O(a)$) or \hypref{h:A2}{A$'$}}. This is not necessary: when the Hessian damping is much stronger than the gradient coefficient, the roles are reversed. Theorem~\ref{thm:strong} are consequences of a single criterion for strong convergence.

\subsection{Proof of Theorem~\ref{thm:strong} }\label{subsec:sconv}
\begin{proposition}[Criterion for strong convergence]\label{prop:critere}
Assume the conditions \eqref{eq:H0}, \eqref{eq:H} and $a(t)\to\infty$, and let $x$ be a solution of \ref{eq:DIN} such that $\int_{t_0}^\infty\delta\,\|\nabla f(x)\|\,dt<\infty$. Then, in addition to the {conclusions of Theorem~\ref{thm:energy}}, we obtain $v(t)$ converges strongly to some $v_\infty\in\HH$ and $x(t)$ converges strongly to  $ P_S(v_\infty)$.
\end{proposition}

\begin{proof}
By {Theorem~\ref{thm:energy}}, the trajectory $x(t)$ is bounded, $f(x(t))\to\fb$, and every weak cluster point of $x(t)$ lies in $S$. Since $\dot v=-\delta\nf(x), \;$ integration over any $[t,t']\subset [t_0,\infty)$ gives
$$
\|v(t')-v(t)\|\le\int_t^{t'}\delta\|\nf(x)\|\,ds\;\hbox{ which tends to }0\;\hbox{ as }\;t,t'\to\infty .
$$
Hence,  $v(t)$ satisfies the Cauchy criterion and converges in norm to some $v_\infty$. Let $p=P_S(v_\infty)$, which is characterized by $\langle v_\infty-p,v-p\rangle\le0$ for all $v\in S$.

Let $q=\frac12\|x-p\|^2$. Forming the inner product of  $\gamma\dot x=v-x-\xi\nf(x)$ (second equation of \eqref{eq:1st-order}) with $x-p$ yields
\[
\gamma\dot q= \langle \gamma\dot x,x-p\rangle = \langle v-x,x-p\rangle-\xi\langle\nf(x),x-p\rangle .
\]
Writing $v-x=(v-p)-(x-p)$, the first term equals $\tau-2q$ with $\tau:=\langle v-p,x-p\rangle$. The second term is nonpositive, since convexity of $f$, $p\in S$ and $\xi\ge0$ ensure $\langle\nf(x),x-p\rangle\ge F\ge0$. Consequently
\begin{equation}\label{eq:q-ineq}
\gamma\dot q+2q\le\tau .
\end{equation}
We claim that $\limsup_{t\to\infty}\tau(t)\le0$. Write 
\begin{equation}\label{eq:q-eq0}
\tau (t) =\langle v(t)-v_\infty,x(t)-p\rangle+\langle v_\infty-p,x(t)-p\rangle. 
\end{equation}
When $t\to \infty$, the first term in \eqref{eq:q-eq0} tends to $0$, since $x$ is bounded and $v(t)-v_\infty \to 0$ in $\HH$. Set 
$$\ell^*:=\limsup_{t\to \infty}\;\langle v_\infty-p,x(t)-p\rangle.$$
 By a double extraction argument, we obtain a sequence $(t_k)$ along which the $\limsup$ is attained as a limit and $x(t_k) \rightharpoonup \hat x$ in $\HH$. Since every weak cluster point of $x(t)$ lies in $S$, it follows that $\hat x\in S$, and hence $\ell^*=\langle v_\infty-p,\hat x-p\rangle\le0$. This ensures the claim.

Let $\Psi:=\Phi^2$, then $\dot\Psi=2\Psi/\gamma$ and $\Psi(t)\to\infty$, because $a(t)\to\infty$ and {$a(t)\le C_a\Phi(t)$}. Multiplying \eqref{eq:q-ineq} by $\Psi/\gamma>0$, we have
\[
\frac{d}{dt}(\Psi q)=\frac\Psi\gamma\,(2q+\gamma\dot q)\le\frac\Psi\gamma\,\tau .
\]
Fix $\varepsilon>0$. Using the claim  $\limsup_{t\to\infty}\tau(t)\le0$, there exists  $T>t_0$ such that $\tau(t)\le\varepsilon$ on $[T,\infty)$. Integrating over $[T,t]$ and using $\int_T^t\Psi/\gamma\,ds=\frac12(\Psi(t)-\Psi(T))$, we obtain
\[
\Psi(t)q(t)\le\Psi(T)q(T)+\frac\varepsilon2\Psi(t).
\]
Dividing by $\Psi(t)$ and letting $t\to\infty$, we get $\limsup_{t\to \infty}\; q(t)\le\varepsilon/2$. Since $\varepsilon>0$ is arbitrary and $q\geq 0$, we deduce $\lim_{t\to \infty}\;q(t)\;=\;0$.
\end{proof}

\begin{proof}[Proof of Theorem~\ref{thm:strong}(a)]
The first assertions follow from {Theorem~\ref{thm:energy}}. For the strong convergence results, applying the Cauchy--Schwarz inequality yields
\[
\int_{t_0}^\infty\delta\|\nf(x)\|\,dt\le\Bigl(\int_{t_0}^\infty\delta\xi\|\nf(x)\|^2dt\Bigr)^{1/2}\Bigl(\int_{t_0}^\infty\frac\delta\xi\,dt\Bigr)^{1/2}.
\]
The first integral on the right-hand side is finite by {Theorem~\ref{thm:energy}(iv)}, while the second one converges by assumption. The conclusion then follows from Proposition~\ref{prop:critere}.
\end{proof}

\begin{proof}[Proof of Theorem~\ref{thm:strong}(b)]
The proof of the first assertions is similar to that of Theorem~\ref{thm:strong}(a).
 Let $z_0\in S$ and $\rho>0$  be such that  the closed ball $\bar B(z_0,\rho)$  is contained in $S$. We first prove that, for every $y\in\HH$,
\begin{equation}\label{eq:interior}
\langle\nf(y),y-z_0\rangle-\bigl(f(y)-\fb\bigr)\ge\rho\,\|\nf(y)\|.
\end{equation}
If $\nf(y)=0$, convexity of $f$ ensures $f(y)-\fb=0$, then both sides vanish. Otherwise, let $e=\nf(y)/\|\nf(y)\|$. Since $z_0+\rho e\in \bar B(z_0,\rho)\subset S$, the first-order convexity inequality at $y$ gives
\[
\fb=f(z_0+\rho e)\ge f(y)+\langle\nf(y),z_0+\rho e-y\rangle=f(y)-\langle\nf(y),y-z_0\rangle+\rho\|\nf(y)\| ,
\]
which proves \eqref{eq:interior}. 

{Combining \eqref{eq:interior}, with $y=x$, and {Theorem~\ref{thm:energy}(iii)}, with $z=z_0$, we get
\[
\rho\int_{t_0}^\infty\delta\,\|\nf(x)\|\,dt\le\int_{t_0}^\infty\delta\bigl(\langle\nf(x),x-z_0\rangle-F\bigr)dt\le \mathcal E_{z_0}^\star<\infty .
\]
}The conclusion follows from Proposition~\ref{prop:critere}.
\end{proof}

{
\begin{remark}[Why the Hessian damping yields strong convergence]\label{rem:mecanisme}
\emph{A proximal reading.} The definition $v=x+\gamma\dot x+\xi\nabla f(x)$ is equivalent to
\[
x(t)=\prox_{\xi(t)f}\bigl(v(t)-\gamma(t)\dot x(t)\bigr).
\]
For every $u\in\HH$, $\prox_{\lambda f}(u)\to P_S(u)$ strongly as $\lambda\to+\infty$ \cite[Theorem~23.44]{BC}. Since $\prox_{\xi f}$ is nonexpansive,
\[
\|x-P_S(v_\infty)\|\le\|v-v_\infty\|+\gamma\|\dot x\|+\|\prox_{\xi f}(v_\infty)-P_S(v_\infty)\|.
\]
Hence, \emph{if} $\xi(t)\to\infty$ and $\gamma(t)\|\dot x(t)\|\to0$, the limit is immediately $P_S(v_\infty)$. This is only a heuristic: $\int\delta/\xi<\infty$ forces $\xi$ to be unbounded but not to tend to $+\infty$, and we do not prove that $\gamma\dot x\to0$. The proof of Proposition~\ref{prop:critere} needs neither property.

\emph{An anchoring effect.} The relation $\gamma\dot x+x+\xi\nabla f(x)=v(t)$ shows that $x$ is permanently drawn towards the anchor $v(t)$, which stabilizes to $v_\infty$, with a weight satisfying $\int dt/\gamma=\infty$. This is the continuous counterpart of the mechanism of Halpern's iteration \cite{Halpern}, and it is close in spirit to Tikhonov regularization, which also selects a particular minimizer \cite{Bruck,CPS}. By contrast, the steepest descent and the proximal point algorithm converge in general only weakly \cite{Baillon,Guler91}.

\emph{Assumption \hypref{h:A2}{A$'$} may fail.} Let $\HH=\R$ and $f(x)=\frac12\max\{x,0\}^2$, so that $S=(-\infty,0]$. {This function satisfies \eqref{eq:H0}, although it is not of class $\mathcal C^2$.} Take $1<\alpha<2$, $\gamma=\xi=t/(\alpha-1)$ and $\delta=\kappa t^{\alpha-2}$; then $\dot a=\delta$, $a\to\infty$ and $\int\delta/\xi<\infty$. Choose $t_0$ large, $x(t_0)>0$, $v(t_0)>0$ with $\rho:=\xi x/v\in(0,2]$ at $t_0$. While $x\ge0$,
\[
\dot\rho=1-\rho+\frac{(2-\alpha)\rho}{t}+\frac{\delta}{\xi}\,\rho^2,\qquad\dot v=-\frac\delta\xi\,\rho\,v .
\]
The first equation keeps $\rho$ in $(0,2]$ for $t_0$ large, and the second one gives $v(t)\ge v(t_0)\exp\bigl(-2\int_{t_0}^t\delta/\xi\bigr)$. Hence $v$ decreases to some $v_\infty>0$, then $\rho\to1$, $x(t)\to0=P_S(v_\infty)$, and
\[
\xi(t)\nabla f(x(t))=\rho(t)v(t)\to v_\infty>0 .
\]
Thus \hypref{h:A2}{A$'$} fails and the trajectory converges strongly. The limit $v_\infty-P_S(v_\infty)$ of $\xi\nabla f(x)$ is a nonzero normal vector to $S$ at $x_\infty$.
\end{remark}
}

\subsection{Rates for strongly convergent trajectories}\label{sec:taux}

The results above give strong convergence but no rate for $\|x(t)-x_\infty\|$. Such rates follow from three ingredients: the speed at which $v(t)$ converges, the distance of the trajectory to $S$, and the position of $v_\infty$ with respect to $S$.
\begin{theorem}\label{thm:G}
Assume that the hypotheses of Proposition~\ref{prop:critere} hold. {Let $p=P_S(v_\infty)$.} For every $t \ge t_0$, define
\[
\Phi(t) = \exp\biggl(\int_{t_0}^t \frac{ds}{\gamma(s)}\biggr), \quad r(t) = \|x(t)-p\|, \quad \varepsilon_v(t) = \|v(t)-v_\infty\|, \quad d(t) = \operatorname{dist}\bigl(x(t),S\bigr),
\]
and set $R = \sup_{t \ge t_0} r(t) < \infty$. Then the following assertions hold:
\begin{enumerate}
\item[(i)] For every $t \ge t_0$,
\[
r(t)^2 \le \frac{r(t_0)^2}{\Phi(t)^2} + \frac{1}{\Phi(t)^2} \int_{t_0}^t \bigl(R\,\varepsilon_v(s) + \|v_\infty-p\|\,d(s)\bigr)\,d\bigl(\Phi(s)^2\bigr).
\]
\item[(ii)] If $v_\infty \in S$ (so that $p = v_\infty$), then for every $t \ge t_0$,
\[
r(t) \le \frac{r(t_0)}{\Phi(t)} + \frac{1}{\Phi(t)} \int_{t_0}^t \varepsilon_v(s)\,d\Phi(s).
\]
\item[(iii)] If $v_\infty \in \interior S$, there exists $T \ge t_0$ such that $v(t) = v_\infty = x_\infty$ for all $t \ge T$, and
\[
x(t) - x_\infty = \frac{\Phi(T)}{\Phi(t)}\bigl(x(T) - x_\infty\bigr) \quad \text{for all } t \ge T.
\]
In particular, $\|x(t) - x_\infty\| = \mathcal{O}\bigl(1/\Phi(t)\bigr) = \mathcal{O}\bigl(1/a(t)\bigr)$ as $t \to \infty$.
\item[(iv)] For every $t \ge t_0$, we have
\[
\varepsilon_v(t) \le \int_t^\infty \delta(s)\|\nabla f(x(s))\|\,ds.
\]
Moreover, if $\xi(s) > 0$ for all $s \ge t_0$ and $\int_{t_0}^\infty \frac{\delta(s)}{\xi(s)}\,ds < \infty$, then
\[
\varepsilon_v(t) \le {\sqrt{\mathcal{E}_p^\star}}\,\biggl(\int_t^\infty \frac{\delta(s)}{\xi(s)}\,ds\biggr)^{1/2}.
\]
Finally, under the growth condition
\begin{equation*}
\hypdef{h:Gr}{Gr} \qquad \text{there exist } c > 0 \text{ and } q \ge 1 \text{ such that } f(x) - \fb \ge c\,\operatorname{dist}(x,S)^q \text{ for all } x \in \HH,
\end{equation*}
we obtain
\[
d(t) \le \biggl({\frac{\mathcal{E}_p^\star}{c\,a(t)}}\biggr)^{1/q} \quad \text{for all } t \ge t_0.
\]
\end{enumerate}
\end{theorem}
\begin{remark}
The growth condition \hypref{h:Gr}{Gr}  holds, for instance, with $q=2$ if $f$ is strongly convex or if $f=\frac12\operatorname{dist}^2(\cdot,C)$ for a closed convex set $C$.
\end{remark}
\begin{proof}
For every $t \ge t_0$, let $q_0(t) = \frac{1}{2}r(t)^2$ and $\tau(t) = \langle v(t)-p, x(t)-p \rangle$. The computation carried out in the proof of Proposition~\ref{prop:critere}--which relies solely on the conditions $p \in S$ and $\xi(t) \ge 0$--yields $\gamma(t)\dot{q}_0(t) + 2q_0(t) \le \tau(t)$. Since $\dot{q}_0(t) = \frac{1}{2}\frac{d}{dt}\bigl(r(t)^2\bigr) = \langle \dot{x}(t), x(t)-p \rangle$, this differential inequality can be written as
\begin{equation}\label{eq:q-ineq-bis}
\frac{\gamma(t)}{2}\frac{d}{dt}\bigl(r(t)^2\bigr) + r(t)^2 \le \tau(t).
\end{equation}
We now estimate $\tau(t)$ by decomposing $v(t)-p = \bigl(v(t)-v_\infty\bigr) + (v_\infty-p)$ and $x(t)-p = \bigl(x(t)-P_S(x(t))\bigr) + \bigl(P_S(x(t))-p\bigr)$. By the Cauchy--Schwarz inequality, we first have
\[
\langle v(t)-v_\infty, x(t)-p \rangle \le \|v(t)-v_\infty\|\,\|x(t)-p\| \le R\,\varepsilon_v(t).
\]
Next, since $P_S(x(t)) \in S$ and $p = P_S(v_\infty)$, the characterization of the orthogonal projection onto a closed convex set implies that $\langle v_\infty-p, P_S(x(t))-p \rangle \le 0$. Applying the Cauchy--Schwarz inequality once more gives
\[
\langle v_\infty-p, x(t)-P_S(x(t)) \rangle \le \|v_\infty-p\|\,\|x(t)-P_S(x(t))\| = \|v_\infty-p\|\,d(t).
\]
Combining these estimates leads to
\begin{equation}\label{eq:tau-bound}
\tau(t) \le R\,\varepsilon_v(t) + \|v_\infty-p\|\,d(t) \quad \text{for all } t \ge t_0.
\end{equation}

\textit{Proof of (i).} Define $\Psi(t) = \Phi(t)^2$, so that $\dot{\Psi}(t) = \frac{2\Psi(t)}{\gamma(t)}$ and $\Psi(t_0) = 1$. Multiplying \eqref{eq:q-ineq-bis} by $\frac{\Psi(t)}{\gamma(t)}$ yields
\[
\frac{d}{dt}\biggl(\frac{1}{2}\Psi(t)r(t)^2\biggr) = \frac{\Psi(t)}{2}\frac{d}{dt}\bigl(r(t)^2\bigr) + \frac{\Psi(t)}{\gamma(t)}r(t)^2 \le \frac{\Psi(t)}{\gamma(t)}\tau(t).
\]
Integrating this inequality over $[t_0, t]$ and noting that $\frac{\Psi(s)}{\gamma(s)}\,ds = \frac{1}{2}\,d\Psi(s)$, we obtain
\[
\Psi(t)r(t)^2 \le r(t_0)^2 + \int_{t_0}^t \tau(s)\,d\Psi(s).
\]
Substituting the upper bound \eqref{eq:tau-bound} for $\tau(s)$ and dividing by $\Psi(t) = \Phi(t)^2$ directly gives (i).

\textit{Proof of (ii).} Assume that $v_\infty \in S$. Then $p = P_S(v_\infty) = v_\infty$, and \eqref{eq:tau-bound} simplifies to $\tau(t) \le \varepsilon_v(t)r(t)$ (since we need not replace $r(t)$ by $R$ when $v_\infty - p = 0$). To avoid dividing by $r(t)$, which may vanish, we introduce for any $\eta > 0$ the regularized function $r_\eta(t) = \sqrt{r(t)^2 + \eta^2} \ge \eta$. Clearly, $r_\eta$ is continuously differentiable with $r_\eta(t)\dot{r}_\eta(t) = \frac{1}{2}\frac{d}{dt}\bigl(r(t)^2\bigr)$. Inequality \eqref{eq:q-ineq-bis} thus becomes
\[
\gamma(t)r_\eta(t)\dot{r}_\eta(t) + r_\eta(t)^2 - \eta^2 \le \varepsilon_v(t)r(t) \le \varepsilon_v(t)r_\eta(t).
\]
Dividing through by $r_\eta(t) > 0$ and using $\frac{\eta^2}{r_\eta(t)} \le \eta$, we find
\[
\gamma(t)\dot{r}_\eta(t) + r_\eta(t) \le \varepsilon_v(t) + \eta.
\]
Multiplying both sides by the integrating factor $\frac{\Phi(t)}{\gamma(t)}$ gives $\frac{d}{dt}\bigl(\Phi(t)r_\eta(t)\bigr) \le \frac{\Phi(t)}{\gamma(t)}\bigl(\varepsilon_v(t) + \eta\bigr)$. Integrating from $t_0$ to $t$ and using $\Phi(t_0) = 1$, we obtain
\[
\Phi(t)r_\eta(t) \le r_\eta(t_0) + \int_{t_0}^t \bigl(\varepsilon_v(s) + \eta\bigr)\,d\Phi(s).
\]
Letting $\eta \to 0^+$ and dividing by $\Phi(t)$ yields (ii).

\textit{Proof of (iii).} If $v_\infty \in \interior S$, there exists $\rho' > 0$ such that the open ball $B(v_\infty, \rho')$ is contained in $S$. Since $f$ is constant on $S$, we have $\nabla f(z) = 0$ for all $z \in B(v_\infty, \rho')$. Furthermore, as $v_\infty \in S$, we have $p = v_\infty$ and $x(t) \to v_\infty$ as $t \to \infty$ (so $x_\infty = v_\infty$). Consequently, there exists $T \ge t_0$ such that $x(t) \in B(v_\infty, \rho')$ for all $t \ge T$. It follows that $\nabla f(x(t)) = 0$ and therefore $\dot{v}(t) = -\delta(t)\nabla f(x(t)) = 0$ for all $t \ge T$. Since $v(t) \to v_\infty$ as $t \to \infty$, we deduce that $v(t) = v_\infty$ for all $t \ge T$. 

On the interval $[T, \infty)$, the second equation of \eqref{eq:1st-order} reduces to $\gamma(t)\dot{x}(t) = v_\infty - x(t)$, which is equivalent to
\[
\frac{d}{dt}\Bigl(\Phi(t)\bigl(x(t) - x_\infty\bigr)\Bigr) = 0 \quad \text{for all } t \ge T.
\]
Integrating from $T$ to $t$ gives $\Phi(t)\bigl(x(t) - x_\infty\bigr) = \Phi(T)\bigl(x(T) - x_\infty\bigr)$, which proves the claimed identity. Finally, from the relation {$a(t) \le C_a\Phi(t)$}, we deduce that $\frac{1}{\Phi(t)} \le {\frac{C_a}{a(t)}}$, establishing the asymptotic bound $\|x(t) - x_\infty\| = \mathcal{O}\bigl(1/\Phi(t)\bigr) = \mathcal{O}\bigl(1/a(t)\bigr)$.

\textit{Proof of (iv).} Since $\dot{v}(s) = -\delta(s)\nabla f(x(s))$ and $v(t') \to v_\infty$ as $t' \to \infty$, integrating $\dot{v}$ over $[t, \infty)$ gives
\[
v(t) - v_\infty = \int_t^\infty \delta(s)\nabla f(x(s))\,ds.
\]
Taking norms immediately yields $\varepsilon_v(t) \le \int_t^\infty \delta(s)\|\nabla f(x(s))\|\,ds$. When $\xi(s) > 0$ for all $s \ge t_0$ and $\int_{t_0}^\infty \frac{\delta(s)}{\xi(s)}\,ds < \infty$, the Cauchy--Schwarz inequality gives
\[
\int_t^\infty \delta(s)\|\nabla f(x(s))\|\,ds \le \biggl(\int_t^\infty \delta(s)\xi(s)\|\nabla f(x(s))\|^2\,ds\biggr)^{1/2} \biggl(\int_t^\infty \frac{\delta(s)}{\xi(s)}\,ds\biggr)^{1/2}.
\]
By {Theorem~\ref{thm:energy}(iv)}, the first factor is bounded above by {$\sqrt{\mathcal{E}_p^\star}$}, which establishes the second estimate on $\varepsilon_v(t)$. Finally, {Theorem~\ref{thm:energy}(i)} ensures that $F(t) \le {\frac{\mathcal{E}_p^\star}{a(t)}}$. Combining this with the growth condition \hypref{h:Gr}{Gr}, we obtain
\[
c\,d(t)^q \le F(t) \le {\frac{\mathcal{E}_p^\star}{a(t)}},
\]
from which the upper bound on $d(t)$ follows directly.
\end{proof}

{
\subsection{Affine solution sets: the selected minimizer}\label{sec:affine}
Suppose that $S=p+V$, where $V$ is a closed linear subspace of $\HH$, and let $\Pi$ be the orthogonal projection onto $V$. For every $x$ and every $g\in\partial f(x)$, we have $\Pi g=0$: indeed, the subgradient inequality gives $\fb=f(p+e)\ge f(x)+\langle g,p+e-x\rangle$ for all $e\in V$, so that $\langle g,e\rangle$ is bounded from above on the subspace $V$.

\begin{proposition}\label{prop:affine}
Assume \eqref{eq:H0}, \eqref{eq:H}, $a(t)\to\infty$ and $S=p+V$. Let $x$ be a solution of \ref{eq:DIN} and $v_0:=x(t_0)+\gamma(t_0)\dot x(t_0)+\xi(t_0)\nf(x(t_0))$. Then, for every $t\ge t_0$,
\[
\Pi x(t)-\Pi v_0=\frac{\Pi x(t_0)-\Pi v_0}{\Phi(t)},
\]
and $x(t)\rightharpoonup P_S(v_0)$ as $t\to\infty$.
\end{proposition}
\begin{proof}
By \eqref{eq:1st-order}, $\Pi\dot v=-\delta\,\Pi\nf(x)=0$, hence $\Pi v(t)=\Pi v_0$. Applying $\Pi$ to the second equation of \eqref{eq:1st-order} gives $\gamma\,\frac d{dt}\Pi x=\Pi v_0-\Pi x$, that is $\frac d{dt}\bigl(\Phi\,(\Pi x-\Pi v_0)\bigr)=0$, which is the claimed identity since $\Phi(t_0)=1$. Moreover, $\Phi(t)\to\infty$, hence $\Pi x(t)\to\Pi v_0$. By Theorem~\ref{thm:energy}(v), $x$ is bounded and its weak cluster points belong to $S$. Any such point $\bar x$ satisfies $\Pi\bar x=\Pi v_0$, and therefore $\bar x=p+\Pi(\bar x-p)=p+\Pi(v_0-p)=P_S(v_0)$. The weak cluster point being unique, the claim follows.
\end{proof}

\begin{remark}
When $S$ is affine, the weak convergence thus requires neither \hypref{h:A1}{A} nor \hypref{h:A2}{A$'$}, and the limit is explicit. If moreover $v(t)$ converges to $v_\infty$, then $\Pi v_\infty=\Pi v_0$, so that $P_S(v_\infty)=P_S(v_0)$; the component of $v_\infty$ orthogonal to $V$ depends in general on the whole trajectory. For example, this applies to $f(x)=\frac12\|Ax-b\|^2$, where $A$ is a bounded linear operator and $f$ attains its minimum, with $V=\ker A$.
\end{remark}
}

\section{Implicit discretization scheme and fast convergence for values}\label{sec:disc}

We start from the first-order form \eqref{eq:1st-order}, with $\mathcal{E}_k$ the discrete analogue of $\mathcal{E}_z$ for $z=\xb$. The key point is to build the scheme so that the \emph{exact} discrete analogue of the continuous proof (differentiating $E$, then convexity) remains valid. As in Section~\ref{sec:lyap}, the hypotheses are not posed in advance: each condition is introduced at the step of the computation that requires it, and they are collected in Theorem~\ref{thm:impl}.

Let $f:\HH\to\R\cup\{+\infty\}$ be a nonsmooth, proper, convex and lower semicontinuous function, with $S=\argmin_{\HH}f\ne\emptyset$. Fix $\xb\in S$, $\fb=f(\xb)$, and write $F_k=f(x_k)-\fb$. Let $(\gamma_k)$ be a positive sequence and $(\delta_k)$, $(\xi_k)$ real sequences. 

Consider the implicit Euler  discretization scheme  of \eqref{eq:1st-order}: Given $x_0\in\dom f$ and $v_0\in\HH$, for $k\ge0$,  the implicit scheme is  given by
\begin{equation}\label{eq:S-def}
\left\{
\begin{aligned}
v_{k+1} - v_k  &= - h\delta_k g_{k+1}, \\
x_{k+1} - x_k &=\; \frac{h}{\gamma_k}(v_{k+1} - x_{k+1}) - \frac{h\xi_k}{\gamma_k}g_{k+1},
\end{aligned}
\right.
\end{equation}
where $g_{k+1} \in \partial f(x_{k+1})$ and $h > 0$ denotes the step size.

\subsection{Proximal algorithm as implicit  discretization}\label{sec:impl-algo}
We begin by reformulating this discretization as a Backward--Forward iterative algorithm to compute \((x_{k+1}, v_{k+1})\) from $(x_k,v_k)$.

\paragraph{Computation of $x_{k+1}$.}
Substituting the first equation of \eqref{eq:S-def} into the second equation yields
\[
x_{k+1} = x_k + \frac{h}{\gamma_k}v_k - \frac{h^2\delta_k}{\gamma_k}g_{k+1} - \frac{h}{\gamma_k}x_{k+1} - \frac{h\xi_k}{\gamma_k}g_{k+1}.
\]
Grouping the terms involving $x_{k+1}$ on the left-hand side and factoring $g_{k+1}$ on the right-hand side, we obtain
\[
\left(1 + \frac{h}{\gamma_k}\right)x_{k+1} = x_k + \frac{h}{\gamma_k}v_k - \frac{h}{\gamma_k}(h\delta_k + \xi_k)g_{k+1}.
\]
Dividing both sides by $1 + \frac{h}{\gamma_k} = \frac{\gamma_k + h}{\gamma_k}$ gives
\[
x_{k+1} + \frac{h(h\delta_k + \xi_k)}{\gamma_k + h}g_{k+1} = \frac{\gamma_k}{\gamma_k + h}x_k + \frac{h}{\gamma_k + h}v_k.
\]
Setting ${\lambda_k} = \frac{h(h\delta_k + \xi_k)}{\gamma_k + h}$ and recalling that $g_{k+1} \in \partial f(x_{k+1})$, this inclusion can be written as
\[
\frac{\gamma_k}{\gamma_k + h}x_k + \frac{h}{\gamma_k + h}v_k \in \bigl(I + {\lambda_k}\partial f\bigr)(x_{k+1}),
\]
which is equivalent to
\begin{equation}\label{eq:x-update}
x_{k+1} = \operatorname{prox}_{{\lambda_k} f}\left(\frac{\gamma_k}{\gamma_k + h}x_k + \frac{h}{\gamma_k + h}v_k\right).
\end{equation}

\paragraph{Computation of $v_{k+1}$.}
From the second equation of \eqref{eq:S-def} (assuming $\xi_k > 0$), we express $h g_{k+1}$ as
\[
h g_{k+1} = \frac{\gamma_k}{\xi_k}\left(x_k - x_{k+1} + \frac{h}{\gamma_k}(v_{k+1} - x_{k+1})\right).
\]
Substituting this expression into the first equation $v_{k+1} = v_k - \delta_k(h g_{k+1})$ gives
\[
v_{k+1} = v_k - \frac{\delta_k\gamma_k}{\xi_k}\left(x_k - x_{k+1} + \frac{h}{\gamma_k}(v_{k+1} - x_{k+1})\right).
\]
Bringing the term involving $v_{k+1}$ to the left-hand side, and multiplying both sides by $\frac{\xi_k}{\xi_k + h\delta_k}$, we obtain
\begin{equation}\label{eq:v-update}
v_{k+1} = \frac{\xi_k}{\xi_k + h\delta_k}v_k - \frac{\delta_k\gamma_k}{\xi_k + h\delta_k}\left(x_k - \left(1 + \frac{h}{\gamma_k}\right)x_{k+1}\right).
\end{equation}

\paragraph{Summary of the explicit update.}
Introducing the shorthand parameters
\[
\omega_k = \xi_k + h\delta_k \qquad \text{and} \qquad \rho_k = \frac{h}{h + \gamma_k} <1,
\]
we have ${\lambda_k} = \omega_k\rho_k$ and $\frac{\gamma_k}{\gamma_k + h} = 1 - \rho_k>0$. Consequently, each iteration of \eqref{eq:S-def} can be computed explicitly via the algorithm :
\begin{equation}\label{eq:algo1}
\left\{
\begin{aligned}
x_{k+1} &= \operatorname{prox}_{\omega_k\rho_k f}\left(x_k + \rho_k(v_k-x_k)\right), \\[4pt]
v_{k+1} &= \frac{\xi_k}{\omega_k}v_k - \frac{\delta_k\gamma_k}{\omega_k}\left(x_k - \frac{h}{\gamma_k\rho_k}x_{k+1}\right).
\end{aligned}
\right.
\end{equation}

{We now eliminate the auxiliary variable $v$, which leads to a form already treated in \cite{ACFR} for differentiable $f$; here $f$ may be nonsmooth. For $k\ge1$, set
\[
\mu_k=\frac{\gamma_{k-1}}{\gamma_k+h},\qquad
\nu_k=\frac{h\,\xi_{k-1}}{\gamma_k+h},\qquad \omega_k=h\delta_k+\xi_k,\qquad
\lambda_k=\frac{h\,\omega_k}{\gamma_k+h},\qquad z_k=\frac{\gamma_kx_k+hv_k}{\gamma_k+h}.
\]

\begin{theorem}[Final form]\label{thm:final-impl}
The scheme \eqref{eq:S-def} with $v_0=x_0$ is equivalent to $x_1=\prox_{\lambda_0f}(x_0)$ and
\begin{equation}\tag{S$'$}\label{eq:Sp}
\boxed{\;x_{k+1}=\prox_{\lambda_kf}\Bigl(x_k+\mu_k\,(x_k-x_{k-1})+\nu_k\,g_k\Bigr),\qquad k\ge1,\;}
\end{equation}
where $g_k=(z_{k-1}-x_k)/\lambda_{k-1}\in\partial f(x_k)$ is given by the previous proximal step, so that no subgradient has to be evaluated. Under \eqref{eq:G-disc} and \eqref{eq:Hxi} it satisfies \eqref{eq:decr-impl}, with $v_k$ reconstructed by
\[
v_{k+1}=v_k-\frac{(\gamma_k+h)\delta_k}{\omega_k}\,(z_k-x_{k+1}),
\]
and $(\gamma_k+h)\delta_k=a_{k+1}$ in the boundary case.
\end{theorem}

\begin{proof}
By \eqref{eq:vk1} at index $k-1$, $hv_k=hx_k+\gamma_{k-1}(x_k-x_{k-1})+h\xi_{k-1}g_k$. Dividing $\gamma_kx_k+hv_k$ by $\gamma_k+h$ gives
\begin{equation}\label{eq:zk-final}
z_k=x_k+\mu_k\,(x_k-x_{k-1})+\nu_k\,g_k .
\end{equation}
By \eqref{eq:x-update}, $x_{k+1}=\prox_{\lambda_kf}(z_k)$ with $g_{k+1}=(z_k-x_{k+1})/\lambda_k$, which gives \eqref{eq:Sp}. Conversely, the iterates of \eqref{eq:Sp} define $g_{k+1}$ and then $v_{k+1}$, and one recovers \eqref{eq:S-def}. Finally, $v_{k+1}=v_k-h\delta_kg_{k+1}$ and $h\delta_k/\lambda_k=\delta_k(\gamma_k+h)/\omega_k$.
\end{proof}}

\subsection{Values rate convergence}\label{sec:impl}

As in the continuous case, set
\begin{equation}\label{eq:ak}
a_k:=\gamma_k\delta_k,\qquad\sigma_k:=a_k+h\delta_k-a_{k+1},\qquad\theta_k:=h\delta_k\xi_k+\tfrac12h^2\delta_k^2 .
\end{equation}
Given $x_0\in\dom f$ and $v_0\in\HH$, then  for $k\ge0$ consider the Lyapunov sequence
$$\mathcal{E}_k:=a_kF_k+\frac12\|v_k-\xb\|^2.$$

\begin{lemma}\label{lem:qimpl}
For every $k\ge0$, 
\[
\tfrac12\|v_{k+1}-\xb\|^2-\tfrac12\|v_k-\xb\|^2=-a_k\langle g_{k+1},x_{k+1}-x_k\rangle-h\delta_k\langle g_{k+1},x_{k+1}-\xb\rangle-\theta_k\|g_{k+1}\|^2 .
\]
\end{lemma}

\begin{proof}
The second equation of \eqref{eq:S-def}, multiplied by $\gamma_k/h$, gives $v_{k+1}=x_{k+1}+\frac{\gamma_k}h(x_{k+1}-x_k)+\xi_kg_{k+1}$, that is
\begin{equation}\label{eq:vk1}
v_{k+1}-\xb=\frac{\gamma_k}h(x_{k+1}-x_k)+\xi_kg_{k+1}+(x_{k+1}-\xb).
\end{equation}
Set $p:=v_{k+1}-\xb$ and $q:=v_k-\xb$, then $p-q=-h\delta_kg_{k+1}$. The identity $\frac12\|p\|^2-\frac12\|q\|^2=\langle p-q,p\rangle-\frac12\|p-q\|^2$ gives
\[
\tfrac12\|v_{k+1}-\xb\|^2-\tfrac12\|v_k-\xb\|^2=-h\delta_k\langle g_{k+1},v_{k+1}-\xb\rangle-\tfrac12h^2\delta_k^2\|g_{k+1}\|^2 .
\]
Inserting \eqref{eq:vk1} and using $\gamma_k\delta_k=a_k$, the three terms of \eqref{eq:vk1} produce $-a_k\langle g_{k+1},x_{k+1}-x_k\rangle$, $-h\delta_k\xi_k\|g_{k+1}\|^2$ and $-h\delta_k\langle g_{k+1},x_{k+1}-\xb\rangle$; the two terms in $\|g_{k+1}\|^2$ together give $-\theta_k\|g_{k+1}\|^2$.
\end{proof}

\begin{lemma}\label{lem:convimpl}
Suppose $\delta_k>0$, then $\mathcal{E}_{k+1}-\mathcal{E}_k\le-\sigma_kF_{k+1}-\theta_k\|g_{k+1}\|^2$.
\end{lemma}

\begin{proof}
First,  by the subgradient inequality at $x_{k+1}$, we have
\begin{equation}\label{eq:conv-impl}
\langle g_{k+1},x_{k+1}-x_k\rangle\ge F_{k+1}-F_k, \quad\hbox{and} \quad\langle g_{k+1},x_{k+1}-\xb\rangle\ge F_{k+1}.
\end{equation}
By Lemma~\ref{lem:qimpl} and \eqref{eq:conv-impl}, adding the variation $a_{k+1}F_{k+1}-a_kF_k$, we obtain
\begin{align*}
\mathcal{E}_{k+1}-\mathcal{E}_k&\le a_{k+1}F_{k+1}-a_kF_k-a_k(F_{k+1}-F_k)-h\delta_kF_{k+1}-\theta_k\|g\|^2\\
&=(a_{k+1}-a_k-h\delta_k)F_{k+1}-\theta_k\|g_{k+1}\|^2=-\sigma_kF_{k+1}-\theta_k\|g_{k+1}\|^2 .\qedhere
\end{align*}
\end{proof}
To establish the decrease (or boundedness) of \(E_{k}\), we rely on the following two conditions, which {control the parameters \(\sigma _{k}\) and \(\theta _{k}\)}:
{
\begin{equation}\tag{H$_{\rm d}$}\label{eq:G-disc}
\sum_{k}\varrho_k<\infty,\qquad\varrho_k:=\frac{[-\sigma_k]_+}{a_{k+1}} .
\end{equation}
The classical requirement $\sigma_k\ge0$, that is $a_{k+1}\le a_k+h\delta_k$, is the case $\varrho_k=0$. Since $a_k+h\delta_k>0$, one always has $\varrho_k<1$.}
and 
\begin{equation}\tag{H$_\xi$}\label{eq:Hxi}
\theta_k\ge0  \iff  \xi_k\ge-\frac{h\,\delta_k}2 .
\end{equation}

\begin{theorem}[Energy decrease]\label{thm:impl}
Let $f$ be proper, convex, lower semicontinuous with $S\ne\emptyset$, and assume $\delta_k>0$, \eqref{eq:G-disc} and \eqref{eq:Hxi}. Then, for every $k\ge0$,
\begin{enumerate}
\item[(a)]  
\((x_k,v_k)\) is  generated by the iterative scheme \eqref{eq:algo1} ;
\item[(b)] 
\begin{equation}\label{eq:decr-impl}
\mathcal{E}_{k+1}+\sigma_k\,F_{k+1}+\theta_k\|g_{k+1}\|^2\le \mathcal{E}_k ;
\end{equation}
\item[(c)] 
{setting $\mathcal E^\star:=\mathcal E_0+\sum_{k\ge0}[-\sigma_k]_+(F_{k+1})$, one has $\mathcal E^\star<\infty$, $\mathcal E_k$ has a limit, $\mathcal E_k\le\mathcal E^\star$, $F_k\le \dfrac{\mathcal{E}^\star}{a_k}$, \;\;$\|v_k-\xb\|^2\le2\mathcal{E}^\star$, \;\;and
\(
\dsum_{k=0}^\infty\bigl(\theta_k\|g_{k+1}\|^2+[\sigma_k]_+(F_{k+1})\bigr)\le \mathcal{E}^\star .
\)}
\end{enumerate}
\end{theorem}
{\begin{proof}
(a) is proved in Subsection \ref{sec:impl-algo}. (b) is justified by Lemma~\ref{lem:convimpl}. Let us prove (c). Since $a_{k+1}F_{k+1}\le\mathcal E_{k+1}$, one has $[-\sigma_k]_+F_{k+1}\le\varrho_k\mathcal E_{k+1}$. Hence \eqref{eq:decr-impl} gives
\[
(1-\varrho_k)\,\mathcal E_{k+1}+[\sigma_k]_+F_{k+1}+\theta_k\|g_{k+1}\|^2\le\mathcal E_k .
\]
{Hence $\mathcal E_k\le\mathcal E_0\prod_{j<k}(1-\varrho_j)^{-1}$. Since $\sum_j\varrho_j<\infty$ and $\varrho_j<1$, this product converges,} so that $(\mathcal E_k)$ is bounded. Hence $[-\sigma_k]_+F_{k+1}\le\varrho_k\mathcal E_{k+1}$ is summable, that is $\mathcal E^\star<\infty$. Summing \eqref{eq:decr-impl} from $0$ to $n-1$ gives
\[
\mathcal E_n+\sum_{k<n}\bigl([\sigma_k]_+F_{k+1}+\theta_k\|g_{k+1}\|^2\bigr)\le\mathcal E^\star .
\]
Moreover $\mathcal E_n-\sum_{k<n}[-\sigma_k]_+F_{k+1}$ is nonincreasing and bounded from below, so $\mathcal E_n$ has a limit. The other bounds follow from the definition of $\mathcal E_k$.
\end{proof}}
\begin{remark}\label{rq:impl}
\begin{enumerate}
\item 
If $\sigma_k>0$, the term $\sigma_kF_{k+1}$ additionally gives $\sum\sigma_kF_{k+1}<\infty$: this is the mechanism behind $\sum_kkF_k<\infty$ in the regime $\alpha>3$ (Section~\ref{app:impl-alpha}).
\item 
The second iteration of \eqref{eq:S-def} is given by $v_k=x_k+\frac{\gamma_{k-1}}h(x_k-x_{k-1})+\xi_{k-1}g_k$ for each $k\ge1$.  Substituting this expression into the first iteration gives : 
\begin{eqnarray}
0 &=& v_{k+1}-v_k+ h\delta_kg_{k+1}  \label{eq:second-ordre}\\
&=& \frac1h\left(\frac{\gamma_k}h(x_{k+1}-x_k)-\frac{\gamma_{k-1}}h(x_k-x_{k-1})\right) +\frac1h\left(x_{k+1}-x_k\right)  
+ \frac1h\left(\xi_kg_{k+1}-\xi_{k-1}g_k\right) +\delta_kg_{k+1}. \nonumber
\end{eqnarray}
This corresponds to the discrete version of $\frac d{dt}(\gamma\dot x)+\dot x+\frac d{dt}\bigl(\xi\nabla f(x)\bigr)+\delta\nabla f(x)=0$, namely  \eqref{eq:sys2b}. Note that \eqref{eq:sys2b} represents a reduced form of the original system \eqref{eq:sys2}.
\end{enumerate}
\end{remark}

\section{Convergence of the iterates}\label{sec:iter}
Consider $\gamma_k>0$, $\delta_k>0$, $\xi_k\ge0$, $a_k=\gamma_k\delta_k$ and {\eqref{eq:G-disc}} as in the previous section, and define the real sequences :
\[
\mathcal{E}_k(z)=a_k\bigl(F_k\bigr)+\tfrac12\|v_k-z\|^2,\qquad \Phi_0=1 \hbox{ and }\Phi_k:=\prod_{j=0}^{k-1}\Bigl(1+\frac h{\gamma_j}\Bigr).
\]
In the boundary case, we have $a_k=a_0\Phi_k$. More generally, $\Phi_k$ replaces $a_k$ as the natural weight, mirroring the role of $\Phi(t)=\exp\left(\int_{t_0}^t \frac1{\gamma}d\tau\right)$  in continuous time.

\subsection{Preliminary lemmas}

\begin{lemma}
\label{lem:communs}
For every $z\in S$ and every $k\ge0$, 
\begin{enumerate}
\item[(a)] $v_{k+1}=x_{k+1}+\dfrac{\gamma_k}h(x_{k+1}-x_k)+\xi_kg_{k+1}$;
\item[(b)] $\langle g_{k+1},x_{k+1}-z\rangle\ge F_{k+1}\ge0$;
\item[(c)] {$\mathcal{E}_{k+1}(z)+\sigma_kF_{k+1}+\theta_k\|g_{k+1}\|^2\le \mathcal{E}_k(z)$}, with $\theta_k=h\delta_k\xi_k+\frac12h^2\delta_k^2\ge h\delta_k\xi_k$.
\end{enumerate}
\end{lemma}

\begin{proof}
(a) derives from \eqref{eq:S-def}. (b) is the subgradient inequality at $x_{k+1}$ with $z\in S$. (c) follows from  \eqref{eq:decr-impl} and $\theta_k\ge h\delta_k\xi_k$ since $\xi_k\ge0$.
\end{proof}

\begin{lemma}
\label{lem:borne-discret}
For every $z\in S$ and every $k\ge0$, we have
$$\|x_k-z\|\le\max\{\|x_0-z\|,{\sqrt{2\mathcal{E}^\star(z)}}\}.$$
\end{lemma}

\begin{proof}
Let $r_k=\|x_k-z\|$ and {$C=\sqrt{2\mathcal{E}^\star(z)}$}. By {Theorem~\ref{thm:impl}(c), $\mathcal{E}_k(z)\le \mathcal{E}^\star(z)$}, hence $\|v_k-z\|\le C$. Taking the scalar product of (a) (with $z$ subtracted) with $x_{k+1}-z$, then
\[
\langle v_{k+1}-z,x_{k+1}-z\rangle=r_{k+1}^2+\frac{\gamma_k}h\langle x_{k+1}-x_k,x_{k+1}-z\rangle+\xi_k\langle g_{k+1},x_{k+1}-z\rangle .
\]
The last term is nonnegative by (b). For the middle one, $\langle p-q,p\rangle=\frac12(\|p\|^2-\|q\|^2+\|p-q\|^2)\ge\frac12(\|p\|^2-\|q\|^2)$ with $p=x_{k+1}-z$ and $q=x_k-z$ gives $\langle x_{k+1}-x_k,x_{k+1}-z\rangle\ge\frac12(r_{k+1}^2-r_k^2)$. The left-hand side is at most $Cr_{k+1}$. Altogether
\[
\Bigl(1+\frac{\gamma_k}{2h}\Bigr)r_{k+1}^2\le C\,r_{k+1}+\frac{\gamma_k}{2h}\,r_k^2 .
\]
Let $m=\max\{r_0,C\}$ and assume $r_k\le m$. If $r_{k+1}>m$, then $Cr_{k+1}\le mr_{k+1}<r_{k+1}^2$ and $r_k^2\le m^2<r_{k+1}^2$, so the right-hand side would be strictly smaller than $(1+\frac{\gamma_k}{2h})r_{k+1}^2$, which is a contradiction. Hence $r_{k+1}\le m$, and by induction $r_k\le m$ for all $k$.
\end{proof}

\begin{lemma}
\label{lem:poids}
For every $n\ge1$, the {following} hold\\
 
 \(
\text{(a) } a_n\le {C_a}\Phi_n; \qquad 
\text{(b) } \displaystyle\sum_{0\le k\le n}\frac{h\Phi_k}{\gamma_k}=\Phi_{n+1}-1; \qquad 
\text{{(c)} } \displaystyle\sum_{0\le k\le n}{\frac{h\Phi_{k}^2}{\gamma_{k}}}\le\frac12\bigl(\Phi_{n+1}^2-1\bigr).
 \)
\end{lemma}

\begin{proof}
{(a) Since $a_{k+1}=a_k+h\delta_k-\sigma_k$ and $[-\sigma_k]_+=\varrho_ka_{k+1}$, one has $(1-\varrho_k)a_{k+1}\le a_k+h\delta_k=a_k(1+h/\gamma_k)$, and induction yields $a_n\le C_a\Phi_n$ with $C_a=a_0\prod_k(1-\varrho_k)^{-1}$.} (b) Since $\Phi_{k+1}-\Phi_k=\Phi_kh/\gamma_k$ for all $k$ and $\Phi_0=1$, summing from $0$ to $n-1$ establishes the claim. (c) Analogously, the result follows by summing $\Phi_{k+1}^2-\Phi_k^2=\Phi_k^2\bigl(\frac{2h}{\gamma_k}+\frac{h^2}{\gamma_k^2}\bigr)\ge\frac{2h\Phi_k^2}{\gamma_k}$.
\end{proof}

\subsection{Proof of weak and strong convergence theorems}\label{sec:hessdom-d}

\begin{proof}[Proof of Theorem~\ref{thm:C}]
{By Theorem~\ref{thm:impl}(c), $\mathcal{E}_k(z)$ has a limit for every $z\in S$ and $a_kF_k\le \mathcal{E}^\star(z)$,} which involves the values-convergence rate, and particularly,  $f(x_k)\to\fb$ since $a_k\to\infty$. {Theorem~\ref{thm:impl}(c) also gives}
\begin{equation}\label{eq:sum-grad}
\sum_{k\ge k_0}h\delta_k\xi_k\|g_{k+1}\|^2\le\sum_{k\ge k_0}\theta_k\|g_{k+1}\|^2\le {\mathcal{E}^\star(z)}<\infty .
\end{equation}
By Lemma~\ref{lem:borne-discret} the sequence $(x_k)$ is bounded, and since 
$f$ is weakly lower semicontinuous, then every weak cluster point lies in $S$, see {Theorem~\ref{thm:energy}(v)}. It remains to show that there is only one. Let $z_1,z_2$ be two weak cluster points of $(x_k)$ and set
\[
D_k=\tfrac12\|x_k-z_1\|^2-\tfrac12\|x_k-z_2\|^2,\quad H_k=\mathcal{E}_k(z_1)-\mathcal{E}_k(z_2)\quad \hbox{and}\quad R_k=\xi_k\langle g_{k+1},z_2-z_1\rangle .
\]
{The sequences $\mathcal{E}_k(z_i)$ are convergent}, then   $H_k\to H_\infty\in\R$. Exactly as in Lemma~\ref{lem:cle}, $D_k=\langle x_k,z_2-z_1\rangle+c_0$ and $H_k=\langle v_k,z_2-z_1\rangle+c_0$, with $c_0=\frac12(\|z_1\|^2-\|z_2\|^2)$. By Lemma~\ref{lem:communs}(a), $v_{k+1}-x_{k+1}=\frac{\gamma_k}h(x_{k+1}-x_k)+\xi_kg_{k+1}$, and $\langle x_{k+1}-x_k,z_2-z_1\rangle=D_{k+1}-D_k$, so
\[
H_{k+1}-D_{k+1}=\langle v_{k+1}-x_{k+1},z_2-z_1\rangle=\frac{\gamma_k}h(D_{k+1}-D_k)+R_k .
\]
Multiplying by $h/\gamma_k$ and rearranging, 
$$\bigl(1+\frac h{\gamma_k}\bigr)D_{k+1}-D_k=\frac h{\gamma_k}(H_{k+1}-R_k).$$ 
Multiplying by $\Phi_k$ and using $\Phi_{k+1}=\Phi_k(1+h/\gamma_k)$, we obtain
\[
\Phi_{k+1}D_{k+1}-\Phi_kD_k=\frac{h\Phi_k}{\gamma_k}\,(H_{k+1}-R_k), \hbox{ for all }k\ge 0.
\]
Summing from $0$ to {$n-1$}, we deduce
\begin{equation}\label{eq:Dn}
D_n=\frac1{\Phi_n}D_0+ \frac1{\Phi_n} \sum_{{0\le k\le n-1}}\frac{h\Phi_k}{\gamma_k}H_{k+1}-\frac1{\Phi_n} \sum_{{0\le k\le n-1}}\frac{h\Phi_k}{\gamma_k}R_k.
\end{equation}
The first term converges to zero, since Lemma~\ref{lem:poids} (a) ensures that $\Phi_n\to\infty$, which implies  $D_0/\Phi_n\to0$. For the second term, we use Lemma~\ref{lem:poids} (b) to justify that {$\sum_{0\le k\le n-1}\frac{h\Phi_k}{\gamma_k}=\Phi_{n}-1$}, and then via the Ces\`aro's means, since   $H_k\to H_\infty$, we obtain $\frac1{\Phi_n} \sum_{{0\le k\le n-1}}\frac{h\Phi_k}{\gamma_k}H_{k+1}$  tends to $H_\infty$, as $n\to \infty$. \\
For the third, we first have $|R_k|\le\|z_2-z_1\|\,\xi_k\|g_{k+1}\|$ and
\[
\frac{h\Phi_k}{\gamma_k}\,\xi_k\|g_{k+1}\|=\bigl(h\delta_k\xi_k\|g_{k+1}\|^2\bigr)^{1/2}\Bigl(\frac{h\Phi_k^2\xi_k}{\gamma_k^2\delta_k}\Bigr)^{1/2}.
\]
{Since $\gamma_k^2\delta_k=\gamma_ka_k$, the square of the second factor is $h\Phi_k^2\xi_k/(\gamma_ka_k)$.} 
Now, {fix} $n>0$ and $0<K<n$, then 
by the Cauchy--Schwarz inequality {and \eqref{eq:Ad}}, we obtain
{
\begin{align*}
\sum_{k=K}^{n-1}\frac{h\Phi_k}{\gamma_k}|R_k|
&\le\|z_2-z_1\|\Bigl(\sum_{k\ge K}h\delta_k\xi_k\|g_{k+1}\|^2\Bigr)^{1/2}\Bigl(\sum_{k=0}^{n-1}\frac{h\Phi_k^2\xi_k}{\gamma_ka_k}\Bigr)^{1/2}\\
&\le\|z_2-z_1\|\sqrt C\,\Phi_n\Bigl(\sum_{k\ge K}h\delta_k\xi_k\|g_{k+1}\|^2\Bigr)^{1/2},
\end{align*}
where $C$ is the supremum in \eqref{eq:Ad}.
}

The finite sum over $k<K$ is a constant $c_K$. Dividing by $\Phi_n$, letting first $n\to\infty$ and then $K\to\infty$ (the tail of the convergent series \eqref{eq:sum-grad} tends to $0$), the third term in \eqref{eq:Dn} divided by $\Phi_n$ tends to $0$. Hence 
\[
\lim_{k\to\infty}D_n= \tfrac12\lim_{n\to\infty}\Bigl(2\langle x_k,z_2-z_1\rangle+\|z_1\|^2-\|z_2\|^2\Bigr) =H_\infty.
\]
Since $z_1,z_2$ are weak cluster points of $(x_k)$, then for subsequences, we have  $x_{k_p}\rightharpoonup z_1$ and $x_{k_q}\rightharpoonup z_2$. We deduce  
\[
H_\infty=\lim_kD_{k_p}=\langle z_1,z_2-z_1\rangle+\tfrac12\bigl(\|z_1\|^2-\|z_2\|^2\bigr)=-\tfrac12\|z_1-z_2\|^2
\] 
and similarly,
\[
H_\infty=\lim_kD_{k_q}=\langle z_2,z_2-z_1\rangle+\tfrac12\bigl(\|z_1\|^2-\|z_2\|^2\bigr)=\tfrac12\|z_1-z_2\|^2.
\] 
Hence $\|z_1-z_2\|^2=0$, and {therefore} the whole sequence   $(x_k)$ converges weakly.
\end{proof}

\begin{lemma}
\label{prop:critere-d}
Assume {\eqref{eq:G-disc}}, $\xi_k\ge0$ and $a_k\to\infty$. If $\sum_kh\delta_k\|g_{k+1}\|<\infty$, then $v_k\to v_\infty$ strongly and $x_k\to P_S(v_\infty)$ strongly.
\end{lemma}

\begin{proof}
By Lemmas~\ref{lem:communs}(c),~\ref{lem:borne-discret}, we have $(x_k)$ is bounded and $f(x_k)\to\fb$, so every weak cluster point lies in $S$. Also,  Lemma~\ref{lem:poids} ensures $\Phi_k\to\infty$. \\
Since $v_{k+1}-v_k=-h\delta_kg_{k+1}$ and $\sum_k\|v_{k+1}-v_k\|<\infty$, we obtain $(v_k)$ is a Cauchy sequence, hence  converges  strongly to some $v_\infty\in \HH$. Set $p:=P_S(v_\infty)$ and $r_k:=\|x_k-p\|$.

Taking the  inner product of $\frac{\gamma_k}h(x_{k+1}-x_k)=(v_{k+1}-p)-(x_{k+1}-p)-\xi_kg_{k+1}$ (see Lemma~\ref{lem:communs}(a)) with $x_{k+1}-p$,  and using $\langle x_{k+1}-x_k,x_{k+1}-p\rangle \ge \frac{1}{2}(r_{k+1}^2-r_k^2)$ along with $\xi_k\langle g_{k+1},x_{k+1}-p\rangle \ge 0$ (Lemma~\ref{lem:communs}(b)), we obtain
\[
\frac{\gamma_k}{2h}\bigl(r_{k+1}^2-r_k^2\bigr)\le\tau_k-r_{k+1}^2 \quad\hbox{ where }\quad \tau_k:=\langle v_{k+1}-p,x_{k+1}-p\rangle .
\]
With $\kappa_k=\frac{\gamma_k}{\gamma_k+2h}\in\,]0,1[$ this rearranges to
\begin{equation}\label{eq:rec-r}
r_{k+1}^2\le\kappa_kr_k^2+(1-\kappa_k)\tau_k .
\end{equation}

As in continuous time, let's prove that $\limsup_{k\to\infty}\tau_k\le 0$. Since $(x_k)$ is bounded and $v_k\to v_\infty$, we have $\langle v_{k+1}-v_\infty, x_{k+1}-p\rangle\to 0$. Extracting a weakly convergent subsequence along a subsequence realizing 
$\limsup_{k\to\infty}\langle v_\infty-p, x_{k+1}-p\rangle$ 
with limit $\hat{x}\in S$, the characterization of $p=P_S(v_\infty)$ gives 
$$\limsup_{k\to\infty}\tau_k \le \lim_{k\to\infty} \langle v_{k+1}-v_\infty, x_{k+1}-p\rangle +
\limsup_{k\to\infty} \langle v_\infty-p, x_{k+1}-p\rangle= \langle v_\infty-p, \hat{x}-p\rangle \le 0.$$

Next, $\prod_{j\ge 0}\kappa_j=0$. Indeed, $\Phi_n\to\infty$ implies $\sum_j\ln(1+h/\gamma_j)=\infty$. If $\gamma_j\le h$ infinitely often, then $\kappa_j\le\frac{1}{3}$ for infinitely many $j$ and the product vanishes since $\kappa_j\in(0,1)$. Otherwise, $h/\gamma_j < 1$ for large $j$, so 
$$
1-\kappa_j = \frac{2h/\gamma_j}{1+2h/\gamma_j} \ge \frac{2}{3}\frac{h}{\gamma_j} \ge \frac{2}{3}\ln(1+h/\gamma_j), 
$$
whose sum diverges; hence $\prod_{j\ge 0}\kappa_j=0$.

Finally, given $\varepsilon>0$, choose $K$ such that $\tau_k\le\varepsilon$ for all $k\ge K$. By~\eqref{eq:rec-r},  for all $k\ge K$,
$$r_{k+1}^2\le\kappa_kr_k^2+(1-\kappa_k)\tau_k \le \kappa_kr_k^2+(1-\kappa_k)\varepsilon \;\Longrightarrow\;
r_{k+1}^2-\varepsilon  \le \kappa_k(r_k^2-\varepsilon),$$ 
 whence, for each $n>K$,  $r_n^2 \le \varepsilon + \bigl(\prod_{j=K}^{n-1}\kappa_j\bigr)(r_K^2-\varepsilon)$. So,  as $n\to\infty$, $0\le \limsup_{n\to\infty}r_n^2 \le \varepsilon$. Since $\varepsilon>0$ is arbitrary, then $r_n\to 0$, i.e., $x_n\to p$ strongly.
\end{proof}

\begin{proof}[Proof of Theorem~\ref{thm:strong-d}(a)]
By Lemma~\ref{lem:communs}, Lemma~\ref{lem:borne-discret} and the first part of the proof of Theorem~\ref{thm:C}, $(x_k)$ is bounded, $f(x_k)\to\fb$ and \eqref{eq:sum-grad} holds. By  the Cauchy--Schwarz inequality,
\[
\sum_kh\delta_k\|g_{k+1}\|\le\Bigl(\sum_kh\delta_k\xi_k\|g_{k+1}\|^2\Bigr)^{1/2}\Bigl(\sum_k\frac{h\delta_k}{\xi_k}\Bigr)^{1/2}<\infty ,
\]
then, Lemma \ref{prop:critere-d} concludes.
\end{proof}

\begin{lemma}
\label{lem:interior-d}
Let $z_0\in S$ and $\rho>0$ be such that $\bar B(z_0,\rho)\subset S$. Then, for every $k\ge0$,
\begin{equation}\label{eq:seq-r}
\mathcal{E}_{k+1}(z_0)+{\sigma_kF_{k+1}}+\theta_k\|g_{k+1}\|^2+\rho\,h\delta_k\|g_{k+1}\|\le \mathcal{E}_k(z_0).
\end{equation}
\end{lemma}
\begin{proof}
Following the lines of the proof of Lemma~\ref{lem:convimpl} with $\bar{x}=z_0$, let us first show that
\[
\langle g_{k+1}, x_{k+1} - z_0 \rangle \ge F_{k+1} + \rho \|g_{k+1}\|.
\]
Indeed, let $g_{k+1} \in \partial f(x_{k+1})$. If $g_{k+1} = 0$, the inequality holds trivially. Otherwise, setting $e_k := g_{k+1}/\|g_{k+1}\|$, we have $z_0 + \rho e_k \in \bar{B}(z_0, \rho) \subset S$. Then,
 the subgradient inequality at $x_{k+1}$ gives
\[
\fb=f(z_0+\rho e_{k})\ge f(x_{k+1})+\langle g_{k+1},z_0+\rho e_{k}-x_{k+1}\rangle = f(x_{k+1})-\langle g_{k+1},x_{k+1}-z_0\rangle +\rho\|g_{k+1}\|,
\]
that is $\langle g_{k+1},x_{k+1}-z_0\rangle\ge F_{k+1}+\rho\|g_{k+1}\|$. 
So, as in the proof of Lemma~\ref{lem:convimpl},    we obtain
\begin{align*}
\mathcal{E}_{k+1}(z_0)-\mathcal{E}_k(z_0)&\le a_{k+1}F_{k+1}-a_kF_k-a_k(F_{k+1}-F_k)-h\delta_kF_{k+1} - \rho h\delta_k\|g_{k+1}\| -\theta_k\|g_{k+1}\|^2\\
&=-\sigma_{k}F_{k+1}- \rho h\delta_k\|g_{k+1}\| -\theta_k\|g_{k+1}\|^2 .
\end{align*}
This completes the proof.
\end{proof}

\begin{proof}[Proof of Theorem~\ref{thm:strong-d}(b)]
Take $z_0$, $\rho$ as in Lemma~\ref{lem:interior-d}. {As in the proof of Theorem~\ref{thm:impl}(c), \eqref{eq:seq-r} gives $\rho\sum_kh\delta_k\|g_{k+1}\|\le \mathcal E^\star(z_0)$, hence $\sum_kh\delta_k\|g_{k+1}\|<\infty$.} 
By {using} Lemma~\ref{prop:critere-d}, we get to the conclusion.
\end{proof}

{
\subsection{Proof of Theorem~\ref{thm:o-d}}
{
\begin{proof}
In this proof, write $m_k=\gamma_{k-1}/h$, $\Delta_k=x_{k+1}-x_k$. By \eqref{eq:second-ordre}, for $k\ge1$, with $g_k\in\partial f(x_k)$,
\[
m_k(\Delta_k-\Delta_{k-1})+(m_{k+1}-m_k+1)\Delta_k+\xi_{k-1}(g_{k+1}-g_k)+p_kg_{k+1}=0 .
\]
Take the scalar product with $m_k\Delta_k$. Use $\langle\Delta_k-\Delta_{k-1},\Delta_k\rangle\ge\frac12(\|\Delta_k\|^2-\|\Delta_{k-1}\|^2)$, the monotonicity of $\partial f$, and $\langle g_{k+1},\Delta_k\rangle\ge F_{k+1}-F_k$. With
\[
\mathcal B_k=\frac{m_k^2}2\|\Delta_{k-1}\|^2+m_kp_kF_k\ge0,
\]
the last two assumptions give
\[
\mathcal B_{k+1}-\mathcal B_k\le-\Bigl(m_k-\frac{(m_{k+1}-m_k)^2}2\Bigr)\|\Delta_k\|^2+(m_{k+1}p_{k+1}-m_kp_k)F_{k+1}\le-\frac{m_k}2\|\Delta_k\|^2+Cp_kF_{k+1}.
\]
{Since $\varepsilon p_k\le[\sigma_k]_++[\varepsilon p_k-\sigma_k]_+$ and $a_{k+1}F_{k+1}$ is bounded, Theorem~\ref{thm:impl}(c) and the second assumption give $\sum_kp_kF_{k+1}<\infty$.} Hence $\mathcal B_k$ converges to some $\ell\ge0$ and $\sum_km_k\|\Delta_k\|^2<\infty$.

As $\inf m_k>0$ and $|m_{k+1}-m_k|\le\sqrt{m_k}$, the ratios $m_{k+1}/m_k$ are bounded from above and from below, and $m_{k+1}p_{k+1}\le(m_k+C)p_k\le C'm_{k+1}p_k$. Therefore
\[
\sum_k\frac{\mathcal B_{k+1}}{m_{k+1}}=\sum_k\Bigl(\frac{m_{k+1}}2\|\Delta_k\|^2+p_{k+1}F_{k+1}\Bigr)<\infty .
\]
{Finally, $a_k\le C_a\Phi_k$ (Lemma~\ref{lem:poids}), so $a_k\to\infty$ implies $\Phi_k\to\infty$, that is $\sum_k1/m_k=\infty$.} Hence $\ell=0$.
\end{proof}
}
}

{
\subsection{Proof of Theorem~\ref{thm:o-int-d}}
\begin{proof}
Set $\Delta_k=x_{k+1}-x_k$. If $\bar B(z_0,\rho)\subset S$, Lemma~\ref{lem:interior-d} gives $\sum_kh\delta_k\|g_{k+1}\|<\infty$, as in the proof of Theorem~\ref{thm:strong-d}(b); since $(x_k)$ is bounded and $F_{k+1}\le\|g_{k+1}\|\,\|x_{k+1}-z_0\|$, it follows that $\sum_kh\delta_kF_{k+1}<\infty$.

Let $w_k=v_k-x_k$ and $\mathcal W_k=(a_k+\xi_k)F_k+\frac12\|w_k\|^2$. Then $w_{k+1}=\frac{\gamma_k}h\Delta_k+\xi_kg_{k+1}$ and $w_{k+1}-w_k=-h\delta_kg_{k+1}-\Delta_k$. Using $\frac12\|w_{k+1}\|^2-\frac12\|w_k\|^2\le\langle w_{k+1}-w_k,w_{k+1}\rangle$ and $\langle g_{k+1},\Delta_k\rangle\ge F_{k+1}-F_k$, we get
\[
\mathcal W_{k+1}-\mathcal W_k\le\bigl(a_{k+1}-a_k+\xi_{k+1}-\xi_k\bigr)F_{k+1}-\frac{\gamma_k}h\|\Delta_k\|^2-h\delta_k\xi_k\|g_{k+1}\|^2 .
\]
Here $a_{k+1}-a_k=h\delta_k-\sigma_k\le h\delta_k+\varrho_ka_{k+1}$, and $a_{k+1}F_{k+1}$ is bounded by Theorem~\ref{thm:impl}(c). Hence the positive part of the first term is summable. Therefore $\mathcal W_k$ has a limit and $\sum_k\frac{\gamma_k}h\|\Delta_k\|^2<\infty$.

Next, $(1-\varrho_k)a_{k+1}\le a_k(1+h/\gamma_k)$ with $\sup_k\varrho_k<1$ and $\inf_k\gamma_k>0$, so that $\frac h{\gamma_k}a_{k+1}\le C'h\delta_k$. It follows that
\[
\frac h{\gamma_k}\mathcal W_{k+1}\le(1+C)C'h\delta_kF_{k+1}+\frac{\gamma_k}h\|\Delta_k\|^2+C''h\delta_k\xi_k\|g_{k+1}\|^2,
\]
whose right-hand side is summable by Theorem~\ref{thm:impl}(c). Since $\sum_kh/\gamma_k=\infty$ (Lemma~\ref{lem:poids}), we conclude that $\mathcal W_k\to0$.

Finally, $\sum_kh^2\delta_k^2\|g_{k+1}\|^2<\infty$ by Theorem~\ref{thm:impl}(c). If $\xi_k\le Ch\delta_k$, then $\xi_k\|g_{k+1}\|\to0$, hence $\frac{\gamma_k}h\|\Delta_k\|\to0$.
\end{proof}
}

{
\subsection{Affine solution sets: the discrete case}
\begin{proposition}\label{prop:affine-d}
Let $f$ be proper, convex and lower semicontinuous with $S=p+V$, $V$ a closed linear subspace. Assume \eqref{eq:G-disc}, $\delta_k>0$, $\xi_k\ge0$ and $a_k\to\infty$. Then, for every $k\ge0$,
\[
\Pi x_k-\Pi v_0=\frac{\Pi x_0-\Pi v_0}{\Phi_k},
\]
and $x_k\rightharpoonup P_S(v_0)$. In particular, if $v_0=x_0$, as for \eqref{eq:Sp}, then $\Pi x_k=\Pi x_0$ for all $k$ and $x_k\rightharpoonup P_S(x_0)$.
\end{proposition}
\begin{proof}
Since $\Pi g_{k+1}=0$ (Subsection~\ref{sec:affine}), \eqref{eq:S-def} gives $\Pi v_k=\Pi v_0$. Applying $\Pi$ to Lemma~\ref{lem:communs}(a) yields $\bigl(1+\frac h{\gamma_k}\bigr)(\Pi x_{k+1}-\Pi v_0)=\Pi x_k-\Pi v_0$, which proves the identity. By Lemma~\ref{lem:poids}(a), $\Phi_k\to\infty$, hence $\Pi x_k\to\Pi v_0$. Finally, $(x_k)$ is bounded (Lemma~\ref{lem:borne-discret}) and its weak cluster points belong to $S$ (Theorem~\ref{thm:impl}(c)); as in Proposition~\ref{prop:affine}, each of them equals $P_S(v_0)$.
\end{proof}
}

{
\section{Integrable perturbations and inexact computations}\label{sec:pert}
\subsection{Continuous time}
Let $e:[t_0,\infty)\to\HH$ be continuous with $\int_{t_0}^\infty\|e(t)\|\,dt<\infty$, and consider
\begin{equation}\label{eq:pert}
\dot v=-\delta\,\nabla f(x)+e,\qquad\gamma\,\dot x=v-x-\xi\,\nabla f(x).
\end{equation}
Equivalently, $\ddot x+\alpha\dot x+\beta\nabla^2f(x)\dot x+b\nabla f(x)=e/\gamma$. For $\alpha(t)=\alpha/t$, the assumption reads $\int t\,\|e/\gamma\|\,dt<\infty$.

\begin{theorem}\label{thm:pert}
Assume \eqref{eq:H0}, \eqref{eq:H}, $a(t)\to\infty$ and $e\in L^1$. Then the following hold.
\begin{enumerate}
\item[(i)] Every solution of \eqref{eq:pert} is global and bounded, $F(t)=\mathcal O(1/a(t))$ and $\int_{t_0}^\infty\delta\xi\|\nabla f(x)\|^2dt<\infty$.
\item[(ii)] Under \hypref{h:A1}{A} or \hypref{h:A2}{A$'$}, $x(t)\rightharpoonup x_\infty\in S$.
\item[(iii)] If $\xi>0$ and $\int\delta/\xi\,dt<\infty$, or if $\interior S\ne\emptyset$, then $v(t)\to v_\infty$ and $x(t)\to P_S(v_\infty)$ strongly.
\item[(iv)] The conclusions of Theorems~\ref{thm:o} and~\ref{thm:o-int} remain valid under their respective assumptions.
\end{enumerate}
\end{theorem}
\begin{proof}
(i) Let $z\in S$, $\varrho=[\dot a-\delta]_+/a$ and $I(t)=\int_{t_0}^t\varrho$. The computation of Theorem~\ref{thm:energy} gives, with $\mathcal D\ge0$ as in its proof,
\[
\dot{\mathcal E}_z+\mathcal D\le\varrho\,\mathcal E_z+\langle e,v-z\rangle\le\varrho\,\mathcal E_z+\|e\|\sqrt{2\mathcal E_z}.
\]
Hence $\mathcal G:=e^{-I}\mathcal E_z$ satisfies $\dot{\mathcal G}\le\sqrt2\,\|e\|\sqrt{\mathcal G}$. For $\eta>0$, it follows that $\frac d{dt}\sqrt{\mathcal G+\eta^2}\le\|e\|/\sqrt2$. Integrating and letting $\eta\to0$, we get $\sqrt{\mathcal G(t)}\le\sqrt{\mathcal G(t_0)}+\frac1{\sqrt2}\int_{t_0}^t\|e\|$. Thus $\mathcal E_z$ is bounded. Consequently, $\varrho\,\mathcal E_z+\|e\|\sqrt{2\mathcal E_z}$ is integrable, so that $\mathcal E_z$ has a limit and $\mathcal D\in L^1$. This gives the estimates and the bound on $\|v-z\|$. The boundedness of $x$ follows as in Theorem~\ref{thm:energy}(v), and every weak cluster point of $x$ belongs to $S$.

(ii) The identity $\gamma\dot D+D=H-R$ of Lemma~\ref{lem:cle} only uses $v-x=\gamma\dot x+\xi\nabla f(x)$, hence it still holds, and $H$ has a limit by (i). The proof of Theorem~\ref{thm:A} applies.

(iii) In both cases $\delta\|\nabla f(x)\|\in L^1$: in the first one by the Cauchy--Schwarz inequality, in the second one because $\mathcal D\ge\rho\,\delta\|\nabla f(x)\|$ for $\bar B(z_0,\rho)\subset S$. Hence $\int\|\dot v\|<\infty$ and $v(t)\to v_\infty$. The rest of the proof of Proposition~\ref{prop:critere} is unchanged.

(iv) For Theorem~\ref{thm:o-int}, let $w=v-x$ and $\mathcal W=(a+\xi)F+\frac12\|w\|^2$. The identity for $\dot{\mathcal W}$ contains the additional term $\langle w,e\rangle$, which is integrable since $w$ is bounded. For Theorem~\ref{thm:o}, one first has $\int\gamma bF<\infty$ as before, the extra term $\langle e,v-z\rangle$ being integrable. Then $\mathcal W=\frac{\gamma^2}2\|\dot x\|^2+\gamma^2bF$ satisfies
\[
\dot{\mathcal W}+\gamma\|\dot x\|^2\le C\gamma bF+\langle e,\gamma\dot x\rangle\le C\gamma bF+\|e\|\sqrt{2\mathcal W}.
\]
Integrating, $\sup_{[t_0,T]}\mathcal W\le M+\sqrt2\,\|e\|_{L^1}\sup_{[t_0,T]}\sqrt{\mathcal W}$ for a constant $M$ independent of $T$, so that $\mathcal W$ is bounded. The right-hand side is then integrable, and one concludes as before.
\end{proof}

\subsection{Inexact proximal iterations}
Consider the perturbed version of \eqref{eq:S-def}
\begin{equation}\label{eq:pert-d}
v_{k+1}-v_k=-h\delta_kg_{k+1}+he_{k+1},
\end{equation}
the second equation being unchanged. It amounts to perturbing the argument of the proximal map:
\[
x_{k+1}=\prox_{\lambda_kf}(z_k+\epsilon_k),\qquad z_k=\frac{\gamma_kx_k+hv_k}{\gamma_k+h},\qquad\epsilon_k=\frac{h^2e_{k+1}}{\gamma_k+h}.
\]
The condition $\sum_k\|e_{k+1}\|<\infty$ thus reads $\sum_k(\gamma_k+h)\|\epsilon_k\|<\infty$; in the regime \eqref{eq:R}, this is $\sum k\|\epsilon_k\|<\infty$.

\begin{theorem}\label{thm:pert-d}
Let $f$ be proper, convex and lower semicontinuous with $S\ne\emptyset$, and assume \eqref{eq:G-disc}, $\delta_k>0$, $\xi_k\ge0$, $a_k\to\infty$ and $\sum_k\|e_k\|<\infty$. Then:
\begin{enumerate}
\item[(i)] $(x_k)$ is bounded, $F_k=\mathcal O(1/a_k)$, and $\sum_k\theta_k\|g_{k+1}\|^2<\infty$;
\item[(ii)] under \eqref{eq:Ad}, $x_k\rightharpoonup x_\infty\in S$;
\item[(iii)] if $\xi_k>0$ and $\sum\delta_k/\xi_k<\infty$, or if $\interior S\ne\emptyset$, then $v_k\to v_\infty$ and $x_k\to P_S(v_\infty)$ strongly;
\item[(iv)] the conclusions of Theorem~\ref{thm:o-int-d} remain valid under its assumptions.
\end{enumerate}
\end{theorem}
\begin{proof}
(i) Let $z\in S$, $p=v_{k+1}-z$ and $q=v_k-z$, so that $p=q+h(e_{k+1}-\delta_kg_{k+1})$. Expanding $\frac12\|p\|^2-\frac12\|q\|^2$ as in the unperturbed case, the only additional terms are $h\langle e_{k+1},q\rangle+\frac{h^2}2\|e_{k+1}\|^2$. Hence
\[
(1-\varrho_k)\mathcal E_{k+1}+[\sigma_k]_+F_{k+1}+\theta_k\|g_{k+1}\|^2\le\mathcal E_k+h\|e_{k+1}\|\sqrt{2\mathcal E_k}+\frac{h^2}2\|e_{k+1}\|^2 .
\]
The right-hand side is $\bigl(\sqrt{\mathcal E_k}+h\|e_{k+1}\|/\sqrt2\bigr)^2$. Therefore
\[
\sqrt{\mathcal E_{k+1}}\le(1-\varrho_k)^{-1/2}\Bigl(\sqrt{\mathcal E_k}+\frac h{\sqrt2}\|e_{k+1}\|\Bigr),
\]
and, by induction, $(\mathcal E_k)$ is bounded. Summing the previous inequality, we obtain the two series and the existence of $\lim\mathcal E_k$. The boundedness of $(x_k)$ follows as in Lemma~\ref{lem:borne-discret}.

(ii) The second equation of the scheme is unchanged, so the identity linking $H_k$, $D_k$ and $R_k$ still holds, and the proof of Theorem~\ref{thm:C} applies.

(iii) In the first case, $\sum h\delta_k\|g_{k+1}\|<\infty$ by the Cauchy--Schwarz inequality. In the second one, the left-hand side of the energy inequality for $z=z_0$ contains the additional term $\rho h\delta_k\|g_{k+1}\|$, as in Lemma~\ref{lem:interior-d}. Hence $\sum\|v_{k+1}-v_k\|<\infty$, and the proof of Lemma~\ref{prop:critere-d} applies.

(iv) With $w_k=v_k-x_k$, the estimate of $\mathcal W_{k+1}-\mathcal W_k$ contains the additional term $h\langle e_{k+1},w_{k+1}\rangle$, which is summable since $(w_k)$ is bounded. The rest of the proof of Theorem~\ref{thm:o-int-d} is unchanged.
\end{proof}
}

\section{\texorpdfstring{The case $\alpha(t)=\alpha/t$}{The case alpha(t)=alpha/t}: recovering the known results}\label{app:profile0}
{We only check that the general assumptions cover the setting of \cite{ACFR}, with $\alpha>1$.

\subsection{Continuous time}\label{app:profile}
\subsubsection{The assumptions of \texorpdfstring{\cite{ACFR}}{Attouch et al.}}
For the system with $\alpha(t)=\alpha/t$, put $w:=b-\dot\beta-\beta/t$. The assumptions of \cite{ACFR} are, for $t$ large:
\begin{itemize}
\item[\hypdef{h:C1}{C1}] $w(t)>0$;
\item[\hypdef{h:C2}{C2}] $(\alpha-3)w(t)-t\dot w(t)\ge0$;
\item[\hypdef{h:C3}{C3}] $(\alpha-3)w(t)-t\dot w(t)\ge\varepsilon b(t)$ for some $\varepsilon\in\,]0,\alpha-1[$;
\item[\hypdef{h:C4}{C4}] $\beta(t)/(tw(t))\to0$;
\item[\hypdef{h:C5}{C5}] $1/(t^2w(t))\to0$.
\end{itemize}
Their energy is, for $z\in S$,
\[
E_{\alpha-1}(t)=t^2w(t)\,\bigl(F(t)\bigr)+\frac12\bigl\|(\alpha-1)(x-z)+t\,\bigl(\dot x+\beta\nabla f(x)\bigr)\bigr\|^2 .
\]
\subsubsection{The choice of the coefficients}\label{sec:cont-alpha}
For $\beta\ge0$ and $b$ given, we choose
\[
\gamma(t)=\frac t{\alpha-1},\qquad\xi(t)=\gamma(t)\beta(t),\qquad a(t)=\frac{t^2w(t)}{(\alpha-1)^2}.
\]

\begin{proposition}\label{prop:profil}\label{prop:dico}
With this choice, \eqref{eq:H} reproduces the system of \cite{ACFR}, and:
\begin{enumerate}
\item $\delta>0$ and $\dot a\le\delta$ are \hypref{h:C1}{C1} and \hypref{h:C2}{C2};
\item $a\to\infty$ is \hypref{h:C5}{C5}, and \hypref{h:C4}{C4} implies \hypref{h:A1}{A};
\item \hypref{h:C3}{C3} implies \hypref{h:M}{M} and $\dot a+\eta\gamma b\le\delta$, with $\eta=\varepsilon/(\alpha-1)$;
\item $\frac d{dt}(t^2b)\le C\,tb$ is the growth condition of Theorem~\ref{thm:o};
\item $\mathcal E_z=(\alpha-1)^{-2}E_{\alpha-1}$, where $E_{\alpha-1}$ is the energy of \cite{ACFR}.
\end{enumerate}
\end{proposition}
\begin{proof}
One has $(1+\dot\gamma)/\gamma=\alpha/t$, $\xi/\gamma=\beta$, $\delta=a/\gamma=tw/(\alpha-1)$ and $(\delta+\dot\xi)/\gamma=w+\dot\beta+\beta/t=b$. Moreover,
\[
\delta-\dot a=\frac{t\bigl((\alpha-3)w-t\dot w\bigr)}{(\alpha-1)^2},\qquad\frac\xi a=\frac{(\alpha-1)\beta}{tw},\qquad\gamma^2b=\frac{t^2b}{(\alpha-1)^2}.
\]
This gives items 1, 2 and 4. Under \hypref{h:C3}{C3}, $\delta-\dot a\ge\varepsilon tb/(\alpha-1)^2=\eta\gamma b=\eta(\delta+\dot\xi)$, and therefore $(1+\eta)\dot a+\eta\dot\xi\le\dot a+\eta(\delta+\dot\xi)\le\delta$. Finally,
\[
v-z=\frac1{\alpha-1}\bigl[(\alpha-1)(x-z)+t\,(\dot x+\beta\nabla f(x))\bigr].\qedhere
\]
\end{proof}

\subsubsection{Recovering \texorpdfstring{\cite[Theorems 2.1 and 2.2]{ACFR}}{Theorems 2.1 and 2.2 of Attouch et al.}}}
\begin{theorem}[{\cite[Thms.~2.1 and 2.2]{ACFR}}]\label{thm:traj-acfr}
Let $\alpha>1$, let $\beta$ be nondecreasing, and assume \hypref{h:C1}{C1}--\hypref{h:C5}{C5}. Then
\[
F(t)=\mathcal O\Bigl(\frac1{t^2w(t)}\Bigr),\qquad\int_{t_0}^\infty t\,\|\dot x(t)\|^2dt<\infty,
\]
and $x(t)$ converges weakly to a point of $S$.
{Moreover, $x$ is bounded and, for every $z\in S$,
\[
\int_{t_0}^\infty t^2\beta w\,\|\nf(x)\|^2dt,\quad\int_{t_0}^\infty t\bigl[(\alpha-3)w-t\dot w\bigr]F\,dt,\quad\int_{t_0}^\infty tbF\,dt,\quad\int_{t_0}^\infty tw\,\langle\nf(x),x-z\rangle\,dt
\]
are finite.}
\end{theorem}
{\begin{proof}
By Proposition~\ref{prop:profil}, the rate is {Theorem~\ref{thm:energy}}, the weak convergence is {Theorem~\ref{thm:A} with Remark~\ref{rem:A1}}, and the integral estimate is Theorem~\ref{thm:o}(i). If moreover $b\ge0$ and $\frac d{dt}(t^2b)\le C\,tb$, Theorem~\ref{thm:o} gives $F(t)=o(1/(t^2b))$ and $\|\dot x(t)\|=o(1/t)$, as in \cite[Theorem~2.1(viii)]{ACFR}.
{For the last assertion, Theorem~\ref{thm:energy}(ii)--(v) gives the boundedness and the first two integrals. Since $\delta-\dot a\ge\eta\gamma b$ (Proposition~\ref{prop:profil}), the third one follows from the second one. Finally, $\beta$ being nondecreasing, $b\ge w$; hence $\int\delta F<\infty$, and Theorem~\ref{thm:energy}(iii) gives the fourth one.}
\end{proof}

\begin{remark}\label{rem:beta-mono}
The monotonicity of $\beta$ assumed in \cite[Theorem~2.2]{ACFR} is not needed, and the weak convergence does not require \hypref{h:C3}{C3}.
\end{remark}

\subsubsection{Two particular choices}\label{sec:alpha3}
{For the profile, $\dot a/a-\delta/a=\dot w/w-(\alpha-3)/t$, so \eqref{eq:H} reads
\[
\int_{t_0}^\infty\Bigl[\frac{\dot w}{w}-\frac{\alpha-3}{t}\Bigr]_+dt<\infty .
\]
It is strictly weaker than \hypref{h:C2}{C2}.

\emph{The critical case $\alpha=3$.} Here the condition reads $\int^\infty[\dot w]_+/w\,dt<\infty$: the function $w$ need not decrease.

\begin{corollary}[$\alpha=3$ with Hessian damping]\label{cor:alpha3}
Let $b\equiv1$ and $\beta\ge0$ be constant. Then every solution of
\[
\ddot x+\frac3t\,\dot x+\beta\,\nabla^2f(x)\,\dot x+\nabla f(x)=0
\]
converges weakly to a minimizer and $F(t)=\mathcal O(1/t^2)$.
\end{corollary}
\begin{proof}
For $t>\beta$, one has $\gamma=t/2$, $\xi=\beta t/2$, $w=1-\beta/t>0$, $a=t(t-\beta)/4$ and $\delta=(t-\beta)/2$. Then $\dot a-\delta=\beta/4$, so that $[\dot a-\delta]_+/a=\beta/(t(t-\beta))$ is integrable at infinity. Moreover $\xi/a=2\beta/(t-\beta)$ is bounded. {Apply Theorem~\ref{thm:energy}(i) and Theorem~\ref{thm:A}.}
\end{proof}

The same proof applies to $b\equiv1$ and $\beta(t)=\beta_0t^{-s}$, $\beta_0>0$, for every $s>-1$, and for $s=-1$ when $\beta_0<1/2$: in all these cases $w$ has a positive limit and $[\dot w]_+$ is integrable. The choice $b=1+\beta/t$, which gives $w\equiv1$, is covered too.
}

{\begin{remark}\label{rem:alpha3-ACFR}
The system with $\alpha(t)=3/t$ and $b\equiv1$ of Corollary~\ref{cor:alpha3} is not covered by \cite{ACFR}. Indeed, $w=1-\beta/t$ and $(\alpha-3)w-t\dot w=-\beta/t$. Hence, for $\beta>0$, condition \hypref{h:C2}{C2}, and a fortiori \hypref{h:C3}{C3}, fail. For $\beta=0$, \hypref{h:C2}{C2} holds with equality, but \hypref{h:C3}{C3}, required in \cite[Theorem~2.2]{ACFR} for the convergence of the trajectories, still fails. In our setting, the excess $\dot a-\delta=\beta/4$ is harmless since $(\dot a-\delta)/a$ is integrable.
\end{remark}}

\begin{remark}[No Hessian damping]\label{rq:temps}
For $\beta=0$ and $b(t)=t^{\alpha-3}$, $\alpha>1$, the change of time $s=\int_0^t\sqrt{b}$ turns the system into $x''+\frac3s\,x'+\nabla f(x)=0$, the critical Nesterov equation studied in {\cite{JR} (trajectories and iterates, finite dimension); see also \cite{BFN} for the iterates in Hilbert spaces}.
\end{remark}

{
\subsubsection{{Strong convergence and rates}}\label{sec:strong-alpha}
{Here $\gamma$, $\xi$, $a$ and $w$ are those of Proposition~\ref{prop:profil}.}

\begin{corollary}[Strong convergence]\label{cor:profil-E}
Suppose $\alpha>1$, $\gamma(t)=\frac t{\alpha-1}$, $\xi(t)=\gamma(t)\beta(t)$ with $\beta(t)>0$, $w(t)>0$, $t^2w(t)\to\infty$ and $(\alpha-3)w(t)-t\dot w(t)\ge0$. Then 
\[
{\xi/a \hbox{ is bounded }}\iff \beta=\mathcal{O}(tw)\quad \hbox{ and }\quad \int_{t_0}^\infty\frac\delta \xi dt <\infty \iff \int_{t_0}^\infty \frac w\beta\,dt<\infty. 
\]
In particular, for $w(t)=\kappa t^{\alpha-3}$ and $\beta(t)=\beta_0t^{-\varsigma}$ with $\beta_0>0$, $\varsigma\in\R$, we have 
\[
{\xi/a \hbox{ is bounded }}\iff  \varsigma\ge2-\alpha\quad  \hbox{  and }\quad 
 \int_{t_0}^\infty\frac\delta \xi dt <\infty \iff \varsigma<2-\alpha .
\]
\end{corollary}

\begin{proof}
By Proposition~\ref{prop:profil}, $\xi(t)/a(t)=(\alpha-1)\beta/(tw(t))$, so {$\xi/a$ is bounded} iff $\beta(t)/(tw(t))$ is bounded. Moreover $\delta/\xi=w/\beta$. For $w(t)=\kappa t^{\alpha-3}$ and $\beta(t)=\beta_0t^{-\varsigma}$, $\beta(t)/(tw(t))=\frac{\beta_0}\kappa t^{2-\alpha-\varsigma}$ is bounded iff $\varsigma\ge2-\alpha$, and $w(t)/\beta(t)=\frac\kappa{\beta_0}t^{\alpha-3+\varsigma}$ is integrable at infinity iff $\alpha-3+\varsigma<-1$, i.e.\ $\varsigma<2-\alpha$. 
\end{proof}

\begin{remark}
\label{rem:gap}
The two alternatives are complementary for power-law coefficients, but not in general: if {\hypref{h:A1}{A} fails} and $\int_{t_0}^\infty\delta/\xi dt=\infty$, neither Theorem~\ref{thm:A} nor Theorem~\ref{thm:strong}(a) applies (Theorem~\ref{thm:strong}(b) does if $\interior S\ne\emptyset$, whatever $\xi$). An example is $\gamma=t/(\alpha-1)$, $w=\kappa t^{\alpha-3}$ and $\beta=t^{\alpha-2}\ln t$, for which $\xi/a\sim\ln t$ and $\int_{t_0}^\infty w/\beta dt =\int_{t_0}^\infty \frac{dt}{t\ln t}=\infty$. This borderline case is open.
\end{remark}

\begin{corollary}[Rates]\label{cor:taux-profil}
Let $\alpha>1$, $\gamma(t)=\frac t{\alpha-1}$, $\xi(t)=\gamma(t)\beta(t)$ with $\beta(t)=\beta_0t^{-\varsigma}$, $\beta_0>0$, and $w(t)=\kappa t^{\alpha-3}$ (boundary case), with $\varsigma<2-\alpha$ (Hessian-dominated regime of Corollary~\ref{cor:profil-E}). \\
Put $\kappa_v=\frac{2-\alpha-\varsigma}2>0$. Then $x(t)\to x_\infty=P_S(v_\infty)$ strongly, and moreover
\begin{enumerate}
\item[(a)] under the condition \hypref{h:Gr}{Gr}, we have $\|x(t)-x_\infty\|=\mathcal{O}\bigl(t^{-\mu/2}\bigr)$ with $\mu=\min\{\kappa_v,(\alpha-1)/q\}$;
\item[(b)] if $v_\infty\in S$, then we have the following asymptotic bounds :
$$\|x(t)-x_\infty\| = \left\{ 
\begin{array}{lll}\mathcal{O}(t^{-\kappa_v})&\hbox{ if }&\kappa_v<\alpha-1,\\ \mathcal{O}(t^{-(\alpha-1)}\ln t)&\hbox{ if }&\kappa_v=\alpha-1, \\  \mathcal{O}(t^{-(\alpha-1)})&\hbox{ if }&\kappa_v>\alpha-1; \end{array}\right.
$$
\item[(c)] if $v_\infty\in\interior S$, then $\|x(t)-x_\infty\|=\mathcal{O}\bigl(t^{-(\alpha-1)}\bigr)$.
\end{enumerate}
\end{corollary}

\begin{proof}
Here $a(t)=\frac{\kappa t^{\alpha-1}}{(\alpha-1)^2}$, $\Phi(t)=(t/t_0)^{\alpha-1}$ and $\frac{\delta(t)}{\xi(t)}=\frac{w(t)}{\beta(t)}=\frac\kappa{\beta_0}t^{\alpha-3+\varsigma}$. Since $\alpha-3+\varsigma<-1$, then $\int_t^\infty\frac\delta\xi\,ds=\frac\kappa{\beta_0}\frac{t^{\alpha-2+\varsigma}}{2-\alpha-\varsigma}$, and Theorem~\ref{thm:G}(iv) gives $\varepsilon_v(t)\le C_1t^{-\kappa_v}$. Under \hypref{h:Gr}{Gr}, we have $d(t)\le C_2t^{-(\alpha-1)/q}$; then $R\varepsilon_v+\|v_\infty-p\|d\le C\,t^{-\mu}$.

(a) We have $\mu\le\alpha-1<2\alpha-2$ and $d(\Phi^2)(s)=(2\alpha-2)t_0^{-(2\alpha-2)}s^{2\alpha-3}ds$, so 
$$\Phi(t)^{-2}\int_{t_0}^tCs^{-\mu}d(\Phi^2)(s) ds\le C\,\frac{2\alpha-2}{2\alpha-2-\mu}\,t^{-\mu}.$$ 
The first term of Theorem~\ref{thm:G}(i) is $\mathcal{O}(t^{-(2\alpha-2)})\le \mathcal{O}(t^{-\mu})$, hence $r(t)^2=\mathcal{O}(t^{-\mu})$.

(b) By Theorem~\ref{thm:G}(ii), we have
$$r(t)\le\Phi(t)^{-1}\Bigl(r(t_0)+C_1(\alpha-1)t_0^{-(\alpha-1)}\int_{t_0}^ts^{\alpha-2-\kappa_v}ds\Bigr).$$ 
Depending on the value of $\kappa_v$, the integral exhibits three distinct asymptotic regimes: \begin{equation*}
\int_{t_0}^ts^{\alpha-2-\kappa_v}ds =
  \begin{cases}
    \mathcal{O}(t^{\alpha-1-\kappa_v}) & \text{if } \kappa_v < \alpha - 1, \\
    \mathcal{O}(\ln t) & \text{if } \kappa_v = \alpha - 1, \\
    \mathcal{O}(1) & \text{if } \kappa_v > \alpha - 1.
  \end{cases}
\end{equation*}
Dividing by $\Phi(t)\sim t^{\alpha-1}$, then leads to the desired convergence.

(c) follows from Theorem~\ref{thm:G}(iii), since $1/\Phi(t)=\mathcal{O}(t^{-(\alpha-1)})$.
\end{proof}
}

\subsection{Discrete time}\label{app:impl-alpha}
\subsubsection{The identification}\label{app:ident}
With $B_k:=k(hb_k+\beta_k-\beta_{k+1})-\beta_{k+1}$, the implicit algorithm of \cite{ACFR} is
\[
\frac{x_{k+1}-2x_k+x_{k-1}}{h^2}+\frac\alpha{kh^2}(x_{k+1}-x_k)+\frac{\beta_k}h(g_{k+1}-g_k)+b_kg_{k+1}=0,\qquad g_k\in\partial f(x_k).
\]
Its energy weight is $\delta_k^{\rm A}:=h(k+1)B_k$, and the assumptions of \cite{ACFR} are, for some $\varepsilon,\underline B>0$:
\begin{itemize}
\setlength{\itemindent}{1.5em}
\item[\hypdef{h:G0}{G1}] $B_k>0$;
\item[\hypdef{h:G02}{G2}] $\delta^{\rm A}_{k+1}-\delta^{\rm A}_k\le h(\alpha-1)B_k$;
\item[\hypdef{h:G1}{G1+}] $B_k\ge\underline B$;
\item[\hypdef{h:G2}{G2+}] $\delta^{\rm A}_{k+1}-\delta^{\rm A}_k\le h(\alpha-1-\varepsilon)B_k$;
\item[\hypdef{h:G3}{G3}] $\beta_{k+1}/B_k\to0$.
\end{itemize}

\begin{theorem}\label{thm:ident}
This algorithm is our scheme \eqref{eq:Sp} with
\[
\gamma_k=\frac{h(k+1)}{\alpha-1},\qquad\xi_k=\gamma_k\beta_{k+1},\qquad\delta_k=\frac{B_k}{\alpha-1}.
\]
\end{theorem}
\begin{proof}
Multiply the recursion by $h^2k/(\alpha-1)$. On the other side, \eqref{eq:second-ordre} reads, with $\Delta_k=x_{k+1}-x_k$,
\[
\frac{\gamma_k}h\Delta_k-\frac{\gamma_{k-1}}h\Delta_{k-1}+\Delta_k+\xi_{k-1}(g_{k+1}-g_k)+(h\delta_k+\xi_k-\xi_{k-1})g_{k+1}=0 .
\]
With the above $\gamma_k$, the first three terms are $\frac k{\alpha-1}(\Delta_k-\Delta_{k-1})+\frac\alpha{\alpha-1}\Delta_k$, and $\xi_{k-1}=\frac{hk\beta_k}{\alpha-1}$. The coefficients of $g_{k+1}$ agree because $h\delta_k+\xi_k-\xi_{k-1}=\frac{h^2kb_k}{\alpha-1}$.
\end{proof}

These assumptions now read as follows. Since $\delta^{\rm A}_k=(\alpha-1)^2a_k$, \hypref{h:G0}{G1} is $\delta_k>0$ and \hypref{h:G02}{G2} is $\sigma_k\ge0$. Under \hypref{h:G1}{G1+}, $a_k=\gamma_k\delta_k\to\infty$; \hypref{h:G2}{G2+} gives $\sigma_k\ge\frac{\varepsilon}{\alpha-1}h\delta_k$; and \hypref{h:G3}{G3} is $\xi_k/a_k=(\alpha-1)\beta_{k+1}/B_k\to0$. Consequently, Theorem~\ref{thm:impl} contains the value estimate of \cite[Theorem~3.1]{ACFR}. {That theorem also involves a parameter $\lambda\in\,]0,\alpha-1]$; our scheme corresponds to $\lambda=\alpha-1$, and the estimates for $\lambda<\alpha-1$ are not reproved here.}

\subsubsection{Recovering \texorpdfstring{\cite[Theorem 3.2]{ACFR}}{Theorem 3.2 of Attouch et al.}}}
\begin{theorem}[{\cite[Thm.~3.2]{ACFR}}]\label{thm:iter-acfr}
Let $\alpha>1$ and assume \hypref{h:G1}{G1+}, \hypref{h:G2}{G2+} and \hypref{h:G3}{G3}. Then the sequence $(x_k)$ generated by the algorithm converges weakly to a point of $S$.
\end{theorem}
{\begin{proof}
By the above, $\delta_k>0$, $a_k\to\infty$, $\sigma_k\ge0$ and $\xi_k\le Ca_k$ for $k$ large. Apply Theorem~\ref{thm:C} from a rank on.
\end{proof}

\begin{theorem}[The case $\beta_k\equiv\beta$, $b_k=1+\beta/(hk)$, $\alpha>3$]\label{thm:D}\label{eq:R}
Here $x_k\rightharpoonup x_\infty\in S$,
\[
F_k=o\Bigl(\frac1{k^2}\Bigr),\qquad\|x_k-x_{k-1}\|=o\Bigl(\frac1k\Bigr),\qquad\sum_kk^2\|g_{k+1}\|^2<\infty .
\]
\end{theorem}
\begin{proof}
Now $B_k=hk$, so
\[
\gamma_k=\frac{h(k+1)}{\alpha-1},\quad\delta_k=\frac{hk}{\alpha-1},\quad p_k=\frac{h(hk+\beta)}{\alpha-1},\quad\sigma_k=\frac{h^2\bigl((\alpha-3)k-2\bigr)}{(\alpha-1)^2}.
\]
As $\alpha>3$, the assumptions of Theorems~\ref{thm:C} and~\ref{thm:o-d} hold for $k$ large. The last estimate follows from Theorem~\ref{thm:impl}(c), since $\theta_k\ge h^2\delta_k^2/2$.
\end{proof}

\subsubsection{{The critical and boundary cases}}\label{sec:impl-alpha}
{\emph{The case $\alpha=3$, $b_k\equiv1$, $\beta_k\equiv\beta\ge0$.} Here $B_k=hk-\beta>0$ for $k>\beta/h$, and $\gamma_k=\frac{h(k+1)}2$, $\delta_k=\frac{hk-\beta}2$, $a_k=\frac{h(k+1)(hk-\beta)}4$, $\xi_k=\beta\gamma_k$. A direct computation gives $\sigma_k=-h(\beta+2h)/4<0$, so that \hypref{h:G02}{G2} fails. Nevertheless $\varrho_k=\mathcal O(1/k^2)$, hence \eqref{eq:G-disc} holds.}

{\begin{corollary}[Iterates for $\alpha=3$]\label{cor:alpha3-d}
Let $f$ be proper, convex and lower semicontinuous with $S\ne\emptyset$, $h>0$ and $\beta\ge0$. {Given $x_0,x_1\in\dom f$ and $g_1\in\partial f(x_1)$,} let $(x_k)$ be generated, {for $k\ge1$,} with $g_k\in\partial f(x_k)$ {($k\ge2$)} given by the previous proximal step, by
\[
x_{k+1}=\prox_{\frac{h(h+\beta)k}{k+3}f}\Bigl(x_k+\frac k{k+3}\bigl(x_k-x_{k-1}+h\beta\,g_k\bigr)\Bigr).
\]
Then $x_k\rightharpoonup x_\infty\in S$ and $F_k=\mathcal O(1/k^2)$.
\end{corollary}
\begin{proof}
This is \eqref{eq:Sp} with the above coefficients{; $v_k$ is recovered from $hv_k=hx_k+\gamma_{k-1}(x_k-x_{k-1})+h\xi_{k-1}g_k$}. Apply Theorem~\ref{thm:C} from a rank $k_1>\beta/h$ on: \eqref{eq:G-disc} holds, $a_k\to\infty$ and $\xi_k/a_k=2\beta/(hk-\beta)$ is bounded.
\end{proof}}

{
\begin{corollary}[$o$ rates at $\alpha=3$]\label{cor:alpha3-o}
Let $\alpha=3$, $b\equiv1$, $\beta\ge0$ constant and $\interior S\ne\emptyset$. Then the trajectories of Corollary~\ref{cor:alpha3} satisfy $F(t)=o(1/t^2)$ and $\|\dot x(t)\|=o(1/t)$, and the iterates of Corollary~\ref{cor:alpha3-d} satisfy $F_k=o(1/k^2)$ and $\|x_k-x_{k-1}\|=o(1/k)$.
\end{corollary}
\begin{proof}
In continuous time, $a=t(t-\beta)/4$, $\xi=\beta t/2$ and $\delta=(t-\beta)/2$; thus $\xi$ and $\xi^2$ are $\mathcal O(a)$, and $\dot\xi=\beta/2\le C\delta$. Apply Theorem~\ref{thm:o-int}. In discrete time, $\xi_k=\beta h(k+1)/2$ and $\delta_k=(hk-\beta)/2$, so that $\xi_k\le Ca_k$, $\xi_k\le Ch\delta_k$ and $\xi_{k+1}-\xi_k\le Ch\delta_k$ for $k$ large. Apply Theorem~\ref{thm:o-int-d} from a rank on.
\end{proof}}

{\emph{The boundary choice.}} The choice $\sigma_k=0$, not allowed by \hypref{h:G2}{G2+}, gives $a_{k+1}=\frac{k+\alpha}{k+1}a_k$, hence $a_k\sim ck^{\alpha-1}$. Theorem~\ref{thm:C} then yields $F_k=\mathcal O(1/k^{\alpha-1})$ and the weak convergence of $(x_k)$, for $\alpha>1$ if $\beta_k=0$, and for $\alpha\ge2$ if $\xi_k=\beta\gamma_k$. For $\alpha>3$ this rate relies on a proximal parameter $\lambda_k\to\infty$. {For $\alpha=3$ and $\beta=0$, it corresponds to $b_k=1+2/k$.}}

\section{{Concluding remarks and open problems}}\label{sec:disc-open}

\subsection{{Summary of the extensions}}
{\begin{center}
\small
\begin{tabular}{@{}p{0.22\textwidth}p{0.34\textwidth}p{0.36\textwidth}@{}}
\toprule
Question & Known result & This paper\\
\midrule
Weak convergence of trajectories & \hypref{h:C1}{C1}--\hypref{h:C5}{C5}, $\beta$ nondecreasing \cite{ACFR} & \hypref{h:C1}{C1}, \hypref{h:C2}{C2}, \hypref{h:C5}{C5}, $\beta=\mathcal O(tw)$ (Theorem~\ref{thm:A})\\[3pt]
$\alpha=3$ with Hessian damping & {for $b=1$, not covered: \hypref{h:C3}{C3} fails, and also \hypref{h:C2}{C2} if $\beta>0$} & covered for $b=1$ and constant $\beta$, for the trajectories and the proximal iterates (Corollaries~\ref{cor:alpha3} and~\ref{cor:alpha3-d})\\[3pt]
Strong convergence & expected under geometric conditions \cite{ACFR} & Hessian-dominated regime, or $\interior S\ne\emptyset$, with rates (Theorems~\ref{thm:strong} and~\ref{thm:G})\\[3pt]
Weak convergence of proximal iterates & \hypref{h:G1}{G1+}, \hypref{h:G2}{G2+}, \hypref{h:G3}{G3} \cite{ACFR} & $\delta_k>0$, $a_k\to\infty$, \eqref{eq:G-disc}, \eqref{eq:Ad} (Theorem~\ref{thm:C})\\[3pt]
Proximal rates, $\alpha>3$, $b_k=1+\beta/(hk)$ & $\mathcal O(1/k^2)$ for the values \cite{ACFR} & $o(1/k^2)$ for the values and $o(1/k)$ for the velocities (Theorem~\ref{thm:D})\\[3pt]
$o$-rates & {$\alpha(t)=\alpha/t$, continuous time} \cite{ACFR} & general $\alpha(t)${, continuous time} and proximal iterates (Theorems~\ref{thm:o} and~\ref{thm:o-d}); no margin needed if $\interior S\ne\emptyset$ (Theorems~\ref{thm:o-int} and~\ref{thm:o-int-d})\\[3pt]
Critical Nesterov ODE ($\beta=0$) & convergence of trajectories {\cite{JR} (finite dimension)} & recovered, after the change of time of Remark~\ref{rq:temps} (Theorem~\ref{thm:A})\\
\bottomrule
\end{tabular}
\end{center}}

\subsection{Strong convergence}

\begin{itemize}
\item \emph{Hessian-dominated regime.} In a general Hilbert space, Theorems~\ref{thm:strong}(a) and~\ref{thm:strong-d}(a) give \emph{strong} convergence, to $P_S(v_\infty)$, for the trajectories and for the iterates, without any uniform convexity or geometric assumption on $f$, as soon as $\int\delta/\xi<\infty$ (resp.\ $\sum h\delta_k/\xi_k<\infty$). In \cite[Remark~2.1]{ACFR} strong convergence is expected only under additional geometric conditions; here the Hessian damping itself provides the missing compactness (Remark~\ref{rem:mecanisme}). This does not contradict Baillon's counterexample \cite{Baillon}, which concerns the steepest-descent curve, where the anchoring term $(v-x)/\gamma$ is absent.
\item If $f$ is uniformly convex at its minimizer, i.e.\ $f(x)-\fb\ge\varphi(\|x-\xb\|)$ with $\varphi$ increasing, $\varphi(t)=0\iff t=0$ (in particular if $f$ is strongly convex), then $f(x_k)\to\fb$ gives $\|x_k-\xb\|\to0$.
\item \emph{Nonempty interior.} If $\interior S\ne\emptyset$, Theorems~\ref{thm:strong}(b) and~\ref{thm:strong-d}(b) give strong convergence for every $\xi\ge0$ (including $\xi=0$): a ball contained in $S$ gives $\int\delta\|\nabla f(x)\|\,dt<\infty$ directly from the energy inequality. For comparison, the same situation was treated for the (AVD) system in \cite{ACPR}.
\item Outside these two regimes, weak convergence cannot be upgraded to strong convergence in general for the steepest-descent curve \cite{Baillon}, and the same should be expected for the inertial dynamics with a fixed gradient scale.
\end{itemize}

\subsection{Open problems}

\begin{itemize}
\item {The subcritical case $1<\alpha<3$ with $b\equiv1$. Without Hessian damping, a recent preprint \cite{Morteza} announces convex functions for which the trajectory of the Nesterov flow does not converge. It remains to understand whether a constant Hessian damping $\beta>0$ restores convergence.}
\item Sharp rates for $\|x(t)-x_\infty\|$ when $v_\infty\notin S$ {(it is not known whether Theorem~\ref{thm:G}(i) is sharp)}, and the discrete counterpart of Theorem~\ref{thm:G} for the implicit scheme.
\item Hessian damping that is neither dominated nor dominating, i.e.\ $\xi/a$ unbounded with $\int\delta/\xi=\infty$ (Remark~\ref{rem:gap}), covered neither by Theorem~\ref{thm:A} nor by Theorem~\ref{thm:strong}(a).
\item {Can the $o$ rates be obtained in the boundary case $\dot a=\delta$ (or $\sigma_k=0$) when $\interior S=\emptyset$? The energy then gives no summability of the values.}
\end{itemize}

\appendix
\section{Appendix}
\subsection{Existence and uniqueness of solution for \texorpdfstring{\ref{eq:DIN}}{(DIN-AVD)}}
\begin{proposition}\label{prop:exist1}
Let $\mathcal{H}$ be a real Hilbert space, $f \colon \mathcal{H} \to \mathbb{R}$ be a differentiable function such that $\nabla f$ is Lipschitz continuous on bounded subsets of $\mathcal{H}$, and let $\delta, \gamma, \xi \colon [t_0, \infty) \to \mathbb{R}$ be continuous functions with $\gamma(t) > 0$ for all $t \geq t_0$. Then, for any initial condition $(x(t_0), v(t_0)) = (x_0, v_0) \in \mathcal{H} \times \mathcal{H}$, the first-order dynamical system \eqref{eq:1st-order}
admits a unique local maximal solution $(x,v) \in \mathcal{C}^1([t_0, T_{\max}); \mathcal{H})^2$ for some $T_{\max} \in (t_0, \infty]$. Moreover, if $\nabla f$ is globally $L$-Lipschitz continuous on $\mathcal{H}$ (or if trajectories remain bounded on finite time intervals via an energy estimate), then $T_{\max} = \infty$, i.e., the solution is global on $[t_0, \infty)$.
\end{proposition}

\begin{proof}
Consider the product Hilbert space $E = \mathcal{H} \times \mathcal{H}$ endowed with the norm $\|(x,v)\|_E = \sqrt{\|x\|_{\mathcal{H}}^2 + \|v\|_{\mathcal{H}}^2}$. Setting $Z(t) = (x(t), v(t)) \in E$, system~\eqref{eq:1st-order} can be written
\begin{equation*}
\dot Z(t) = \mathcal{F}(t, Z(t)), \qquad Z(t_0) = (x_0, v_0),
\end{equation*}
where $\mathcal{F} \colon [t_0, \infty) \times E \to E$ is defined for all $t \geq t_0$ and all $(x,v) \in E$ by
\begin{equation*}
\mathcal{F}(t, x, v) = \left( \frac{1}{\gamma(t)}(v - x) - \frac{\xi(t)}{\gamma(t)}\nabla f(x) \;,\; -\delta(t)\nabla f(x) \right).
\end{equation*}

\paragraph{Step 1: Local existence and uniqueness.}
Since $\delta, \gamma, \xi$ are continuous on $[t_0, \infty)$ and $\gamma(t) > 0$, the mapping $t \mapsto \mathcal{F}(t, x, v)$ is continuous on $[t_0, \infty)$ for every fixed $(x,v) \in E$. 

Next, let $T > t_0$ and let $B \subset E$ be a bounded subset. Then there exists $R > 0$ such that $\|x\|_{\mathcal{H}} \leq R$ for all $(x,v) \in B$. By assumption, $\nabla f$ is $L_R$-Lipschitz continuous on the closed ball $\overline{B}_{\mathcal{H}}(0, R)$ for some constant $L_R > 0$. Furthermore, by continuity on the compact interval $[t_0, T]$, there exists $M_T > 0$ such that
\begin{equation*}
\max\left\{ \frac{1}{\gamma(t)},\; \frac{|\xi(t)|}{\gamma(t)},\; |\delta(t)| \right\} \leq M_T, \qquad \forall t \in [t_0, T].
\end{equation*}
Consequently, for all $(x_1, v_1), (x_2, v_2) \in B$ and all $t \in [t_0, T]$, we have
{
\begin{align*}
\|\mathcal{F}(t, x_1, v_1) - \mathcal{F}(t, x_2, v_2)\|_E
&\leq \frac{1}{\gamma(t)}\bigl(\|v_1 - v_2\|_{\mathcal{H}} + \|x_1 - x_2\|_{\mathcal{H}}\bigr) \\
&\quad + \Bigl(\frac{|\xi(t)|}{\gamma(t)} + |\delta(t)|\Bigr)\|\nabla f(x_1) - \nabla f(x_2)\|_{\mathcal{H}} \\
&\leq M_T \|v_1 - v_2\|_{\mathcal{H}} + M_T(1 + 2L_R)\|x_1 - x_2\|_{\mathcal{H}} \\
&\leq C(T, R)\,\|(x_1, v_1) - (x_2, v_2)\|_E,
\end{align*}}
for a suitable constant $C(T, R) > 0$. Thus, $\mathcal{F}$ is continuous in $t$ and locally Lipschitz continuous in $(x,v)$ uniformly on compact time intervals. By the Cauchy--Lipschitz (Picard--Lindel\"of) theorem in Banach spaces, there exists a unique maximal solution $Z = (x,v) \in \mathcal{C}^1([t_0, T_{\max}); E)$ defined on a maximal interval $[t_0, T_{\max})$ with $t_0 < T_{\max} \leq \infty$.

\paragraph{Step 2: Global existence ($T_{\max} = \infty$).}
Suppose by contradiction that $T_{\max} < \infty$. By the blow-up alternative, we must have
\begin{equation}\label{eq:blowup}
\limsup_{t \to T_{\max}^-} \|Z(t)\|_E = +\infty.
\end{equation}
If $\nabla f$ is globally $L$-Lipschitz continuous on $\mathcal{H}$, then $\|\nabla f(x)\|_{\mathcal{H}} \leq \|\nabla f(0)\|_{\mathcal{H}} + L\|x\|_{\mathcal{H}}$ for all $x \in \mathcal{H}$. Using the boundedness of the coefficients $\frac{1}{\gamma(t)}$, $\frac{|\xi(t)|}{\gamma(t)}$, and $|\delta(t)|$ on $[t_0, T_{\max}]$, there exist constants $A, B > 0$ such that
\begin{equation*}
\|\mathcal{F}(t, Z(t))\|_E \leq A\|Z(t)\|_E + B, \qquad \forall t \in [t_0, T_{\max}).
\end{equation*}
Integrating $\dot Z(s) = \mathcal{F}(s, Z(s))$ over $[t_0, t]$ for any $t \in [t_0, T_{\max})$ yields
\begin{equation*}
\|Z(t)\|_E \leq \|Z(t_0)\|_E + B(T_{\max} - t_0) + A \int_{t_0}^t \|Z(s)\|_E\,ds.
\end{equation*}
{Denote by $y(t)$ the right-hand side. Then $\dot y=A\|Z(t)\|_E\le Ay$, hence $\frac d{dt}\bigl(e^{-At}y(t)\bigr)\le0$, and therefore}
\begin{equation*}
\|Z(t)\|_E \leq \bigl(\|Z(t_0)\|_E + B(T_{\max} - t_0)\bigr)e^{A(T_{\max} - t_0)} < \infty, \qquad \forall t \in [t_0, T_{\max}),
\end{equation*}
which contradicts~\eqref{eq:blowup}. (When $\nabla f$ is only Lipschitz on bounded sets, {and \eqref{eq:H0}, \eqref{eq:H} hold, the boundedness of $Z$ on $[t_0,T_{\max})$ follows from the estimates of Theorem~\ref{thm:energy}.}) Therefore, $T_{\max} = \infty$, and $(x,v) \in \mathcal{C}^1([t_0, \infty); \mathcal{H})^2$ is the unique global solution.
\end{proof}

\end{document}